\documentclass[a4paper, 12pt, oneside]{amsart}
\usepackage[T1]{fontenc}
\usepackage[utf8]{inputenc}
\usepackage[dvipsnames]{xcolor}
\usepackage{amsbsy,amsmath,amsthm,amssymb,hyperref,paralist}
\usepackage[edge-length=1cm]{dynkin-diagrams}
\usepackage{xfrac}
\usepackage{tikz-cd}
\usepackage{tikz}
\usepackage{subcaption}
\usepackage{bm}
\usepackage{paralist}
\usepackage{microtype}

\usetikzlibrary{positioning}

\usepackage[
hyperref=true,backref=true,
backend=bibtex,
style=alphabetic, 
citestyle=alphabetic, 
sorting=nyt,
url = false,
doi = false,
isbn = false,
giveninits=true
]{biblatex}  
\usepackage{csquotes}

\newtheorem{theorem}{Theorem}[section]
\newtheorem{lemma}[theorem]{Lemma}
\newtheorem{proposition}[theorem]{Proposition}

\newtheorem{corollary}[theorem]{Corollary}
\newtheorem{remark}[theorem]{Remark}

\theoremstyle{definition}
\newtheorem{construction}[theorem]{Construction}
\newtheorem{definition}[theorem]{Definition}
\newtheorem{example}[theorem]{Example}

\newcommand{\CC}{\mathbb{C}}
\renewcommand{\L}{\mathcal{L}}
\newcommand{\RR}{\mathbb{R}}

\newcommand{\QQ}{\mathbb{Q}}
\newcommand{\ZZ}{\mathbb{Z}}

\newcommand{\PP}{\mathbb{P}}
\newcommand{\A}{\mathbb{A}}

\newcommand{\ssum}{\mathbin{\natural_{S^1}}}
\newcommand{\csum}{\mathbin{\#_{S^1}}}

\newcommand{\CO}{{\mathcal{O}}}
\newcommand{\CT}{{\mathcal{T}}}

\newcommand{\X}{{\mathcal{X}}}

\newcommand{\Z}{{\mathcal{Z}}}
\newcommand{\D}{{\mathcal{D}}}

\newcommand{\lkinfty}[1]{\lk^\infty(#1)}
\newcommand{\coinfty}[1]{\co^\infty(#1)}

\newcommand{\modfrac}[2]{\sfrac{#1}{(#2\;\mathbf{mod}\;#1)}}
\newcommand{\rmax}{{\overline{r}}}
\newcommand{\rmin}{{\underline{r}}}

\newcommand{\fanX}{%
\begin{tikzpicture}[scale=0.9, >=stealth]
  \fill[blue!20] (0,0) -- (0,4) -- (5,4) -- (5,3) -- cycle;
  \fill[red!20] (0,0) -- (0,-3) -- (1.5,-3) -- cycle;

  \draw[step=1cm, gray!25, thin] (0,-3) grid (5,4);

  \draw[thick, ->] (0,0) -- (0,1);
  \draw[thick, ->] (0,0) -- (5,3);
  \draw[thick, ->] (0,0) -- (0,-1);
  \draw[thick, ->] (0,0) -- (1,-2);

  \node[left] at (0,1) {\scriptsize $(0,1)$};
  \node[above right] at (5,3) {\scriptsize $(p,q)$};
  \node[left] at (0,-1) {\scriptsize $(0,-1)$};
  \node[right] at (1,-2) {\scriptsize $(p',-q')$};
  \node[blue] at (2.5,3) {$\sigma$};
  \node[red]  at (0.5,-2.2) {$\sigma'$};

\end{tikzpicture}
}

\newcommand{\fantX}{%
\begin{tikzpicture}[scale=0.9, >=stealth]
  \fill[blue!20] (0,0) -- (0,4) -- (4,4) -- cycle;                    
  \fill[cyan!25] (0,0) -- (4,4)-- (5,4) -- (5,{10/3}) -- cycle;               
  \fill[blue!45] (0,0) -- (5,{10/3}) -- (5,3) -- cycle;               

  \fill[red!20] (0,0) -- (0,-3) -- (1.5,-3) -- cycle;

  \draw[step=1cm, gray!25, thin] (0,-3) grid (5,4);

  \draw[thick, ->] (0,0) -- (0,1);
  \draw[thick, ->] (0,0) -- (1,1);
  \draw[thick, ->] (0,0) -- (3,2);
  \draw[thick, ->] (0,0) -- (5,3);
  \draw[thick, ->] (0,0) -- (0,-1);
  \draw[thick, ->] (0,0) -- (1,-2);

  \node[left] at (0,1) {\scriptsize $(0,1)$};
  \node[above right] at (5,3) {\scriptsize $(p,q)$};
  \node[above] at (1,1) {\scriptsize $(1,\lceil\sfrac{q}{p}\rceil)$};
  \node[left] at (0,-1) {\scriptsize $(0,-1)$};
  \node[right] at (1,-2) {\scriptsize $(p',-q')=(1,-\lceil\sfrac{q'}{p'}\rceil)$};
\end{tikzpicture}
}
\DeclareMathOperator{\dist}{dist}

\DeclareMathOperator{\spec}{Spec}
\DeclareMathOperator{\proj}{Proj}

\DeclareMathOperator{\Hom}{Hom}

\DeclareMathOperator{\id}{id}

\DeclareMathOperator{\SO}{SO}
\DeclareMathOperator{\coker}{coker}
\DeclareMathOperator{\co}{Co}
\DeclareMathOperator{\lk}{Lk}

\DeclareMathOperator{\Hilb}{Hilb}

\title[Milnor fillings for lens spaces]{Milnor fillings for non-standard contact structures on lens spaces}
\author{Shahryar Ghaed Sharaf}
\address{Institut f\"ur Mathematik, Friedrich-Schiller-Universität Jena, Germany}
\email{shahryar.ghaed.sharaf@uni-jena.de}

\author[H. S\"uß]{Hendrik S\"uß}
\address{Institut f\"ur Mathematik, Friedrich-Schiller-Universität Jena, Germany}
\email{hendrik.suess@uni-jena.de}
\begin{document}
\maketitle

\begin{abstract}
  For each lens space which admits non-standard tight contact structures we show that for at least one such contact structure all minimal symplectic fillings arise as Milnor fibres of  non-normal toric surface singularities.  
\end{abstract}

\section{Introduction}

Lens spaces  are a relatively simple, yet, fundamentally important example class of closed $3$-manifolds. They are tightly linked to the theory of (normal) toric surface singularities. Indeed, every lens space $L(p,q)$ can be obtained as the link of the (normal) toric surface singularity of type $\sfrac{1}{p}(1,q)$. As such it is naturally equipped with a contact structure. We refer to this contact structure as the \emph{standard} one. A fundamental question in contact geometry asks which symplectic manifolds are bounded by a given contact manifold. For lens spaces with their standard contact structure this question has been answered by Lisca in \cite{zbMATH05216373}. On the other hand, this problem is closely related to the deformation theory of toric surface singularities. Every smoothing of a normal toric surface singularity naturally provides in form of the Milnor fibre a symplectic filling of the standard contact structure on the corresponding lens space. Conversely, every minimal symplectic filling can be obtained in this way, see \cite{zbMATH05788162}. Hence, for the standard contact structure on lens spaces every minimal symplectic filling has an algebraic realisation via the deformation theory of surface singularities. It is natural to ask to whether this behaviour extends to all tight contact structures on lens spaces. It is clear that Milnor fibres of normal, hence isolated, singularities, will only fill the standard contact structures. Hence, in order to obtain fillings of non-standard contact structures we will have to study deformations of non-normal surface singularities and, indeed, in \cite{zbMATH05183764} Caubel provides a series of non-normal hypersurface singularities, whose Milnor fibres provide fillings for a particular non-standard contact structure on every lens space of the form $L(2k,1)$. Determining the topology of Milnor fibres for non-hypersurfaces  is generally hard. To our knowledge there are almost no existing results beyond the case of cyclic quotient singularities with \cite{zbMATH07232802} being a notable exception. On the other hand, it is clear from Fossati's work \cite{fossatithesis} that for most lens spaces, fillings by Milnor fibres of hypersurfaces do not exist.  One of the aims of this paper is to provide a construction of Milnor fibres, which fill at least one non-standard tight contact structure for every lens space, which admits such contact structures at all. We are also able to pin down precisely which contact structures can be filled by our construction.

Tight contact structures on lens spaces were classified by Honda in \cite{zbMATH01533625}. The classification is given in terms of sequences of so-called rotation numbers. In Section~\ref{sec:cont-struct-lens} we introduce a way to measure the distances between such a sequence and that of a standard contact structure.  For a tight contact structure $\xi$ on a lens space we call this distance the \emph{complexity} of $\xi$. Hence, complexity-$0$ contact structures are precisely the standard ones. Now, the contact structures, which can be filled by Milnor fibres from our construction turn out to be the ones of complexity~$1$. In fact, our results are stronger. \begin{theorem}[{=Theorem~\ref{thm:Milnor-fibres}}]
Up to diffeomorphism every minimal symplectic filling of a complexity-$1$ contact structure on a lens space can be realised as a Milnor fibre of a non-normal toric surface singularity.
\end{theorem}
Since  every lens space with at least one non-standard tight contact structure also admits a complexity-$1$ contact structure we immediately obtain the following conclusion.
\begin{corollary}
  Every lens space, which admit a non-standard tight contact structure also admits one, whose minimal symplectic fillings can all be realised as Milnor fibres of  non-normal toric surface singularities.
\end{corollary}
To prove these results we rely heavily on the classification of symplectic fillings due to \cite{zbMATH07618817}. More precisely, their splitting and gluing procedure for fillings is very transparently mirrored in our algebraic construction.

\medskip
In a different direction and as a direct consequence of the $\CC^*$-equivariant nature of our construction we obtain the following result.
\begin{theorem}[{=Corollary~\ref{cor:S1-invariance-of-cplx-1}}]
  Every complexity-1 contact structure on a lens space is isotopic to one that is invariant under an $S^1$-action.
\end{theorem}
Note, that by \cite{zbMATH08154511} only the standard contact structures are invariant under an action of the $2$-torus $T=S^1\times S^1$. It is therefore natural to conjecture that the complexity-$1$ structures are precisely the ones which are invariant under an $S^1$-action.

\medskip
Our construction of fillings for complexity-$1$ contact structures takes three steps. As a first step in Section~\ref{sec:lens-spaces-as-inftylinks} we realise the lens space as the \emph{link at infinity} of a, not necessarily smooth, affine open subvariety $X$ of a toric variety $X'$. In Section~\ref{sec:identify-contact-struct} we identify the contact structure on the link at infinity in terms of Honda's classification. In the second step of our construction in Section~\ref{sec:deformations} we degenerate $X$ to a non-normal toric variety $Z$ and identify the boundary of the Milnor fibre of $Z$ with the link at infinity of $X$. In order to obtain a smooth filling of the contact structure as a thirds step we deform $X$ to a smooth variety $\X_t$. Then the so-called \emph{compact core} of $\X_t$, on the one hand, provides a minimal symplectic filling and, on the other hand, can be identified with the Milnor fibre of $Z$.

\subsection*{Acknowledgement}
We would like to thank Andr\'as N\'emethi for pointing us to the problem of realising fillings of non-standard contact structures on lens spaces as Milnor fibres of surface singularities. We also thank Nathan Ilten for his idea how to combine deformation and degeneration into a single family via compactifications in projective space.

\section{Preliminaries}
\subsection{Links and compact cores}
We follow the terminology of \cite{zbMATH01533579}.
\begin{definition}\label{LinkAlg}
  Consider a semialgebraic set $X \subset \RR^n$ and some point $x \in X$. The (local) \emph{link} of $(X,x)$ is defined as  the intersection $\lk_x{X}:=X \cap \rho^{-1}(\epsilon)$. Here, $\rho \colon X \rightarrow \RR_{\geq 0}$ is real analytic and proper with $\rho^{-1}(0)=\{x\}$ and $\epsilon$ is assumed to be sufficiently small.

  The \emph{compact core} of $X$ is defined as the intersection
  $\coinfty{X}:=X \cap \rho^{-1}([0,R])$ and the \emph{link at infinity} as $\lkinfty{X}:=X \cap \rho^{-1}(R)$. Here, $\rho \colon X \to \RR_{\geq 0}$ is real analytic and proper and $R$ is assumed to be sufficiently large.
\end{definition}

\begin{lemma}
  \label{lem:link+core-welldefined}
  The local link, the compact core and the link at infinity are well-defined up to stratified homeomorphisms, i.e. different choice of $\rho$ and $R$ lead to homeomorphic stratified spaces.

  If $X$ is preserved by a linear $\SO_2$-action and we assume $\rho$ to be $\SO_2$-invariant, then compact core and link with induced $\SO_2$-action are well-defined up to equivariant stratified homeomorphisms.

  If $X \subset \CC^n$ is complex algebraic with isolated singularities and $\rho$ strictly plurisubharmonic, then the local link and the link at infinity carry a natural contact structure, which again is independent of the choices made.

  If $X \subset \CC^n$ is complex algebraic and smooth and $\rho$ strictly plurisubharmonic, then the compact core carries a Liouville structure, which is independent of the choices made.
\end{lemma}
\begin{proof}
 The claim about local link follows from \cite[Proposition 3.5]{Durfee1983NeighborhoodsOA}, and the claim about compact core and link at infinity follows from \cite[Section 3]{zbMATH07681495}.

To show the second statement, we use the equivariant version of semi-algebraic local triviality shown by Park in \cite{park2007equivariant}. By applying \cite[Theorem 1.3]{park2007equivariant} to a given $\SO_2$-invariant $\rho: X \rightarrow \mathbb{R}_{\geq 0}$ we obtain a finite set of points $Z \subset \mathbb{R}_{\geq 0}$, such that for each connected component $C_{i} \subset  \mathbb{R}_{\geq 0} \setminus Z$, there exists a semi-algebraic $\SO_2$-homeomorphism $\phi_{i}: \rho^{-1}(C_{i}) \rightarrow C_{i} \times \rho^{-1}(c_{i})$ such that $\rho \vert_{\rho^{-1}(C_{i})}=p_{i} \circ \phi_{i}$, where $c_{i} \in C_{i}$ and $p_{i}:C_{i} \times \rho^{-1}(c_{i}) \rightarrow C_{i}$ is the projection. We still need to show that the local link is well-defined and does not depend on the chosen $\rho$. Let $\rho_{1}$ and $\rho_{2}$ be two functions as above such that $\rho_{1} \neq \rho_{2}$. Recall that $\rho_{1}$ and $\rho_{2}$ have finitely many critical values. Let $\delta_{1} >0$ be some positive number smaller than all critical values of $\rho_{1}$. Similarly, we define $\delta_{2}>0$. Without loss of generality, we assume that the set $S:= \rho^{-1}_{2}([0,\delta_{2}]) \setminus \rho^{-1}_{1}([0,\delta_{1}))$ is non-empty. Define the function $\rho:S\rightarrow [0,1]$ by $\rho(x)=\frac{\rho_{1}(x)-\delta_{1} }{(\rho_{1}(x)-\delta_{1} )-(\rho_{2}-\delta_{2} ) }$. Using \cite[Lemma 3.6]{Durfee1983NeighborhoodsOA}, we show that the function $\rho$ has no critical value and is $\SO_2$-invariant. Applying \cite[Theorem 1.3]{park2007equivariant} to $\rho$ shows the claim, since $\rho^{-1}(0)=\rho_{1}^{-1}(\delta_{1})$ and $\rho^{-1}(1)=\rho_{2}^{-1}(\delta_{2})$. The statement about the link at infinity can be shown similarly. Finally, for the statement about the compact core, we consider the semialgebraic set $\hat X = \{(x,r) \in X \times \RR \mid \rho(x) \leq r\} \subset \RR^{n+1}$ with $\hat \rho \colon \hat{X} \to \RR$ and $\hat \rho(x,r)=|r|$. Note that $\hat{\rho}$ is $\SO_{2}$-invariant. 
The compact core of $X$ is the link at infinity of $\hat{X}$, which is unique by the above consideration.
  
The statement about the contact structure of the local link can be found e.g. in \cite{zbMATH03721658}. The corresponding statement for the link at infinity can be found in \cite[Prop.~3.3]{zbMATH01965484} and the Liouville statement follows from Lemma~2.2 in \cite{zbMATH05504309} as discussed in Example~2.3 of the same paper.
\end{proof}

\subsection{Boundary circle sums and round $1$-handle attachments}
In this section, we briefly recall the notions of boundary circle sums and round 1-handle attachments.

Let $W_{1}$ and $W_{2}$ be compact oriented n-manifolds with boundaries and let $\gamma_{i} \subset \partial W_{i}$ be embedded circles. The boundary circle sum along $\gamma_{1}$ and $\gamma_{2}$ denoted by $W_{1} \ssum W_{2}$ is constructed as follows. Since the circles $\gamma_{1}$ lies in the boundary $\partial W_{1}$, its normal bundle is a half disc bundle. More explicitly, a closed tubular neighbourhood $H_{T_{1}}$ of $\gamma_{1}$ in $W_{1}$ is homeomorphic to $S^{1} \times D^{n-1}_{+}$, where $ D^{n-1}_{+}$ is half-disk in $\mathbb{R}^{n-1}$ with boundary $S^{n-2}$ such that $H_{T_{1}} \cap \partial W_{1} \approx S^{1} \times D^{n-2}$. We refer to $H_{T_{1}}$ as a half-tubular neighbourhood of $\gamma_{1}$. Let $H_{T_{2}}$ be a half-tubular neighbourhood of $\gamma_{2}$ in $W_{2}$ and $\phi:H_{T_{1}} \rightarrow H_{T_{2}}$  a homeomorphism. Let $A_{i}=\overline{ W_{i} \setminus H_{T_{i}} }$ for $i=1,2$. 
 The boundary circle sum 
 is the following push-out
	\begin{equation}
	\begin{tikzcd}
		\partial H_{T_{1}} \cap A_{1} \arrow[d,hookrightarrow] \arrow[r,"\phi \vert"] &  	\partial H_{T_{2}} \cap A_{2} \arrow[r,hookrightarrow]  & A_{2} \arrow[d]  \\
		A_{1} \arrow[rr] & & A_{1} \cup_{\phi \vert} A_{2} 
	\end{tikzcd}. \label{eq:pushout-circle-sum}
\end{equation}
In the upcoming discussion, the homeomorphism $\phi$ is clear from the context; hence we use the notation $W_{1} \ssum W_{2}:=A_{1} \cup_{\phi \vert} A_{2} $. Note that the homeomorphism type of the topological space $W_{1} \ssum W_{2}$ depends on the homeomorphism $\phi$ and the isotopy classes of the circles $\gamma_{1}$ and $\gamma_{2}$.

A round $1$-handle is defined as the product of an $(n-1)$-dimensional $1$-handle with a circle: $S^{1}\times D^{1}\times D^{n-2}$. The round $1$-handle is attached to the $n$-manifold $W$ along the union $(S^{1}\times \{0\}\times D^{n-2})\sqcup(S^{1}\times \{1\}\times D^{n-2})$
embedded in $\partial W$. Consider the case $W=W_{1}\sqcup W_{2}$, the disjoint union of two compact manifolds with boundary, where $S^{1}\times \{0\}\times D^{n-2}\subset \partial W_{1}$ and $S^{1}\times \{1\}\times D^{n-2}\subset \partial W_{2}$.
Then, using the existence of collar neighbourhoods of $S^{1}\times \{0\}\times D^{n-2}$ and $S^{1}\times \{1\}\times D^{n-2}$, one can show that attaching a round $1$-handle results in a space that is homeomorphic to the circle sum $W_{1}\ssum W_{2}$.

We obtain the \emph{ordinary} circle sum of the boundaries as $$\partial M_{1} \csum \partial M_{2} \approx \partial (W_{1} \ssum W_{2}).$$ In other words, up to homeomorphism, the boundary of $W_{1} \ssum W_{2}$ can be described as follows. Let $M_{i}= \partial W_{i}$ for $i \in \{1,2\}$. Note that $U_{T_{i}}:=H_{T_{i}} \cap M_{i} \approx S^{1} \times D^{n-2}$ is a tubular neighbourhood of $S^{1}$ in $M_{i}$. The boundary of $\partial (W_{1} \ssum W_{2})$ is obtained by gluing $M_{1}$ and $M_{2}$ using the homeomorphism $\phi \vert : U_{T_{1}} \rightarrow U_{T_{2}}$, which is the following push-out $P$:
\begin{equation*}
	\begin{tikzcd}
	U_{T_{1}} \arrow[d,hookrightarrow] \arrow[r,"\phi \vert"] &  	U_{T_{2}} \arrow[r,hookrightarrow]  & M_{2}  \arrow[d]  \\
		M_{1}  \arrow[rr] & & P( \approx \partial (W_{1} \ssum W_{2}))
	\end{tikzcd}.
\end{equation*}

\subsection{Plumbed $4$- and $3$-manifolds}
\label{sec:plumbed-3-manifolds} 
In this section, we give a brief introduction to the topological constructions of plumbed $4$- and $3$\nobreakdash-manifolds. Assume we are given a finite simple graph, with edges labelled with a sign and vertices labelled with a pair $(g,e)$ consisting of two integers called genus and Euler number.  Then there is an construction for an associated so-called \emph{plumbed} $4$-manifold with boundary. The boundary of the plumbed $4$-manifold is referred to as the associated plumbed $3$-manifold.

We restrict ourselves to the case of trees and present an inductive construction of the associated plumbed $4$-manifold. For every vertex $v$ in the graph the construction comes with an open subset which carries the structure of a $D^2$-bundle $E_v \to S_v$ over some surface. These open subsets are pairwise disjoint.

The $4$-manifold associated with a vertex labelled by $(g,e)$ is a disk bundle with Euler number $e$ over a closed surface of genus $g$. 
Consider two trees $\Gamma_{1}$ and $\Gamma_{2}$ with distinguished vertices $v_{1}$ and $v_{2}$ in $\Gamma_1$ and $\Gamma_2$,  respectively. For $s\in\{1,-1\}$ let $\Gamma^s$  be the tree obtained by connecting $v_1$ and $v_2$ with an edge labelled with $s$. Assume that the $4$-manifolds $W_1$ and $W_2$ associated with $\Gamma_{1}$ and $\Gamma_{2}$ have been constructed. Let $E_{1} \rightarrow S_{1}$, $E_{2} \rightarrow S_{2}$ be the disk bundles associated with the distinguished vertices $v_{1}$ and $v_2$, respectively. We choose trivialising neighbourhoods $U_{1}(\approx D^{2} \times D^{2})$ in $E_1 \subset W_1$ and $U_{1}(\approx D^{2} \times D^{2})$ in $E_2 \subset W_2$. The $4$-manifold $W^s$ associated with the graph $\Gamma^s$ is defined by
\(W^s:=W(\Gamma^s):=W_1 \cup_{\phi_s} W_2,\)
where the plumbing homeomorphism $ \phi_s \colon U_{1}(\approx D^{2} \times D^{2}) \rightarrow U_{2}(\approx D^{2} \times D^{2})$ is given by $(x,y) \mapsto (s \cdot y, s \cdot x)$. The bundles $E_{v_1} \to S_{v_1}$ and $E_{v_2} \to S_{v_2}$ in $W^s$ are obtained as the images of $E_1\setminus U_1$ and $E_2 \setminus U_2$, respectively, in $W^s$. The $D^2$-bundles corresponding to the other vertices of $\Gamma^s$ are simply the images of the corresponding bundles from $W_1$ and $W_2$, respectively, in $W^s$.

From the inductive construction it follows that for every tree $\Gamma$ there is a self-homeomorphisms on $W(\Gamma)$ reversing the orientation of fibre and base in each of the disc bundles $E_v \to S_v$. It follows that for trees changing the label of an edge does not change the homeomorphism type of the corresponding $4$-manifold. Indeed, note that the $4$-manifolds $W^+$ and $W^{-}$ can be constructed as push-outs in the category of topological spaces. Let $W_1 \xrightarrow{\approx} W_1$ be a homeomorphism that reverses the orientations on the fibres and the bases. Composing this homeomorphism with the coprojection of the push-out diagram yields a map $W_1 \xrightarrow{\approx} W_1 \rightarrow W^-$. Furthermore, we define the map $W_{2} \rightarrow W^-$ to be the coprojection in the push-out diagram of $W^-$. By using the universal property of push-outs, we have the following commutative diagram:
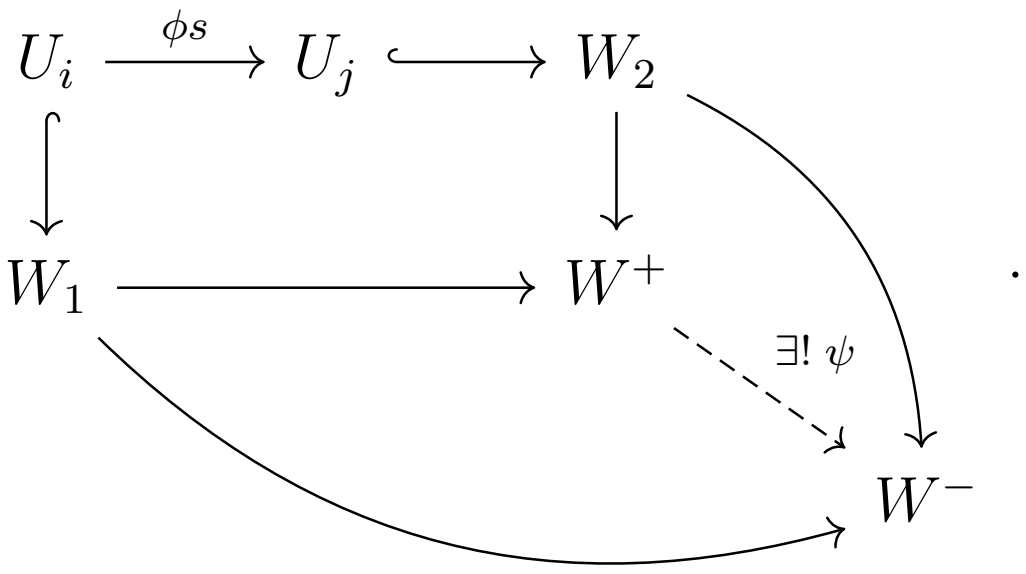
\begin{equation*}
	\begin{tikzcd}
		U_{i} \arrow[d,hookrightarrow] \arrow[r,"\phi{s}"] &  	U_{j} \arrow[r,hookrightarrow]  &W_{2} \arrow[d] \arrow[rdd,bend left] &  \\
		W_1 \arrow[rr] \arrow[rrrd,bend right] & & W^{+} \arrow[rd,dashed,"\exists! \; \psi"]& \\
		&&&W^- 
	\end{tikzcd}.
\end{equation*}
From the construction, it follows that the map $\psi:W^+ \rightarrow W^-$ is a homeomorphism. In particular, we are interested in the induced isomorphism on the second homology groups $\psi_{\ast}:H_{2}(W^+) \rightarrow H_{2}(W^-)$. Note that the second homology group of $W^{+}$ can be decomposed as $H_{2}(W^{+})\cong H_{2}(W_{1}) \oplus H_{2}(W_{2})$. An immediate consequence of the above consideration is that, in this decomposition, the induced isomorphism is given by $\psi_{\ast}=(-\id_{H_{2} (W_{1}) })\oplus \id_{H_{2} (W_{2}) }$.

As mentioned above, the $3$-dimensional manifold $M(\Gamma^s)= \partial W(\Gamma^s)$ is referred to as the $3$-manifold associated with the plumbing graph $\Gamma^s$. Alternatively, one can construct the $3$-manifold $M^s:=M(\Gamma^s)$ as follows. The $3$-manifold associated with a vertex labelled by $(g,e)$ is an $S^{1}$-bundle with Euler number $e$ over a closed surface of genus $g$.

Let $\Gamma^s$ be obtained from connecting the trees $\Gamma_{1}$ and $\Gamma_{2}$ via an edge with label $s\in \{1,-1\}$ as before. Let $E_{i} \rightarrow S_{i}$ be the $S^{1}$-bundle associated with the distinguished vertex $v_{i}$ for $i=1,2$. We choose a trivialising neighbourhoods $V_{1}(\approx S^{1} \times D^{2})$ in $E_1 \subset M_1:=M(\Gamma_{1})$ and $V_{2}(\approx S^{1} \times D^{2})$ in $E_2 \subset M_2:=M(\Gamma_{2})$.
The $3$-manifold associated with the graph $\Gamma^s$ is defined to be $$M^s=M(\Gamma^s):=\big(M_1 \setminus \operatorname{int}(V_{1}) \big) \cup_{ \psi_{s}} \big( M_{2} \setminus \operatorname{int}(V_{2}) \big),$$ where the plumbing homeomorphism $ \psi_{s}:\partial V_{1}(\approx S^{1} \times S^{1}) \rightarrow \partial V_{2}(\approx S^{1} \times S^{1})$ is given by $(x,y) \mapsto (s \cdot y, s \cdot x)$.

In this work, we are only interested in the plumbing graphs where all the vertices are labelled with genus $0$. We will therefore omit the genus in our notation. Furthermore, by convention, any edge without a label is treated as having a positive label. A more analytically flavoured treatment of the above discussion—and a proof that the above construction is unique not only up to homeomorphism but also up to diffeomorphism—can be found in Hirzebruch’s lecture notes \cite[Section 4]{HirzebruchLecNot}. There we also find the plumbing description of the lens space $L(p,q)$  via a chain of vertices of genus $0$ and label $-a_i$, where the $a_i$ are given by the Hirzebruch-Jung continued fraction expansion
\begin{align*}
\modfrac{p}{q}=[a_1,\ldots,a_r]:=a_1 - \cfrac{1}{a_2 - \cfrac{1}{\ddots - \cfrac{1}{a_r}}}.	
\end{align*}
Here, we denote by $(q \;\mathbf{mod}\; p)$ the representative of $q + p\ZZ$ , which lies between $0$ and $p$.

\subsection{Plumbing graphs and link diagrams} 
Let $\Gamma$ be a plumbing graph and $W(\Gamma)$ the associated $4$-dimensional manifold. To each plumbing graph there corresponds a link diagram $L$. Attaching $2$-handles to the unique $0$-handle $D^{4}$ according to the link diagram $L$ results in a $4$-dimensional manifold $W(L)$. It is well known that the manifolds $W(\Gamma)$ and $W(L)$ are diffeomorphic. Furthermore, each construction endows the second homology group $H_{2}(-)$ with a canonical basis. Our goal is to construct an explicit homeomorphism $W(L) \xrightarrow{\approx} W(\Gamma)$ that allows us to study the induced isomorphism $H_{2}(W(L)) \xrightarrow{\cong} H_{2}(W(\Gamma))$. We perform this task for a general tree graph and the corresponding link diagram by induction.

The $4$-manifold associated with a vertex labelled by $a$ is a disk bundle with Euler number $a$ over $S^{2}$. The corresponding link diagram to this single vertex, is an unknot $K(=S^{1}) \subset \partial D^{4}$ with framing $a$. The associated $4$-manifold is obtained as follows. Consider the tubular neighbourhood $U (\approx K \times D^{2}) \subset \partial D^{4}$ of the unknot $K$ and let $\phi:S^1 \times D^{2} \rightarrow D^{2} \times D^{2}$ be an embedding given by $(e^{it},re^{is}) \mapsto (e^{-it},re^{i(-at+s)})$. Note that each unknot $K \subset \partial D^{4}$, up to ambient isotopy of $\partial D^{4}$, can be embedded in the boundary of $D^4$ by the inclusion $$S^1 \approx \partial D^{2} \times \{0\} \hookrightarrow D^2 \times D^2 \approx D^{4}.$$ The $4$-manifold $W(K)$ can be constructed as the following push-out:
\begin{equation*}
	\begin{tikzcd}
		S^1 \times D^{2} \arrow[r,hookrightarrow] \arrow[d,"\phi"] & D^{4}  \arrow[d] \\
		D^{2} \times D^{2} \arrow[r] & W(K)
	\end{tikzcd}.
      \end{equation*}

      Topologically, the above operation is attaching the $2$-handle $D^{2} \times D^{2}$ to the $0$-handle $D^{4}$ using the framing $a$. A disk bundle $E$ with Euler number $a$ can be obtained by gluing $U_{1}^{E}(\approx D^{2} \times D^{2} )$ and $U_{2}^{E}(\approx D^{2} \times D^{2} )$ along their boundaries, i.e., $E \approx U_{1}^{E} \cup_{\theta} U_{2}^{E}$, where the homeomorphism $\theta$ is given by $\theta	(e^{it},re^{is})=(e^{-it},re^{i(-at+s)})$. Hence, $E$ is obtained by the same push-out diagram as $W(K)$ above.

 Following the plumbing construction in Section~\ref{sec:plumbed-3-manifolds}, for $i=1,2$, we choose trivialising neighbourhood $U_{i} \subset E_{i}$, where $E_{i} \rightarrow S_{i}^{2}$ is the associated disk bundle to the distinguished vertex $v_{i}$. It follows that the $4$-manifold associated with the graph $\Gamma$ is homeomorphic to the following push-out:
	\begin{equation}\label{PushOut3}
	\begin{tikzcd}
		U_{1} \arrow[d,hookrightarrow] \arrow[r,"\phi_{s}"] &  	U_{2} \arrow[r,hookrightarrow]  & W(\Gamma_{2}) \arrow[d]  \\
		W(\Gamma_{1}) \arrow[rr] & & W(\Gamma)  
	\end{tikzcd},
\end{equation}
where the plumbing homeomorphism $\phi_{s}$ is given by $\phi_{s}:U_{1} (\approx D^{2} \times D^{2}) \rightarrow U_{2}(\approx D^{2} \times D^{2})$ given by $(re^{it},r' e^{it'}) \mapsto (r' e^{s(it')},r e^{s(it)})$, for $s \in \{+1,-1\}$.

For $i=1,2$, assume that $L_{i}$ is the link diagram corresponding to the graph $\Gamma_{i}$ and that the homeomorphism $W(\Gamma_{i}) \rightarrow W(L_{i})$ has been constructed.

We first explain how to obtain the link diagram $L$ associated with the graph $\Gamma$ from the link diagrams $L_{1}$ and $L_{2}$, using the construction above. Note that the image of $U_i$ in $W(L_i)$ intersects $K_i$, the unknot corresponding to the distinguished vertex $v_i$, and is disjoint from every other unknot in $L_i$.

Consider embeddings $L_i \hookrightarrow D_i^4$ of the links, together with subsets $U_i \subset D_i^4$, such that $U_i \approx D^2 \times D^2$ and $U_i \cap N(K_i) \approx I \times D^2$, where $N(K_i) (\approx K_i \times D^2) \subset \partial D^{4}_{i}$ is a tubular neighbourhood of $K_i$ in the boundary, and $I$ is an interval. Moreover, assume that $U_i$ is disjoint from every other unknot in $L_i$. 
For $i=1,2$, let, up to ambient isotopy of $\partial D^4_i$, the unknot $K_{i}=\{(z,w) \in D^{4}_i \; \vert \; |z|=1\}$. Let $U_{i}=\{(re^{it},w) \in D^4_i \; | \; |w|\leq \epsilon\;,\; 0\leq t \leq \eta, \; 1-\eta' \leq r \leq 1 \}$. It follows that $U_i \approx D^{4}$ and for $\epsilon$, $\eta$, $\eta'$ small enough $U_i$ is disjoint form all other unknots in $L_{i}$. Note that, the space $B:=D^{4}_{1} \cup_{\phi_{s}} D^{4}_{2} \approx D^{4}$, where $\phi_{s}:U_{1} \rightarrow U_{2}$ is a plumbing homeomorphism. The images of $K_1$ and $K_2$ in $B$ are disjoint and they form a Hopf link in $B$. Furthermore, the gluing results in the embedding of the link $L \hookrightarrow B$ which is obtained as follows. We remove the unknot $K_{1}$ from $L_{1}$ and replace it with an unknot, with framing equals to framing of $K_{1}$, that forms a Hopf link with $K_{2}$, trivial link with all other unknot in $L_{2}$, and for each unknot in $L_1$, the new unknot together with that unknot forms a link equivalent to the link formed by $K_1$ together with that unknot. Since a plumbing homeomorphism is used to attach $W(\Gamma_{1})$ and $W(\Gamma_{2})$, the link diagram $L$ is the associated with the graph $\Gamma$. Note that, since we are working with link diagrams obtained from tree graphs, the symmetric linking-number matrix $\{\operatorname{lk}(K_i,K_j)\}_{1\le i,j\le n}$
determines the isotopy type of the link $L$ uniquely, where $K_1,\dots,K_n$ are the components of $L$. Note that the space obtained by first constructing the link $L \subset B$ and then attaching the $2$-handles according to the framings on the unknots is homeomorphic to the $4$-manifold obtained by plumbing $W(L_1)$ and $W(L_2)$ along the images of $U_1$ and $U_2$, respectively. By abuse of notation, we denote the image of $U_i$ in $W(L_i)$ by $U_i$ as well. Hence, we obtain $W(L)$ as the following push-out 
        \begin{equation}\label{PushOut2}
		\begin{tikzcd}
			U_{1}   \arrow[r,"\phi_{s}"] \arrow[d,hookrightarrow] & U_{2}\arrow[r,hookrightarrow] &W(L_{2})\arrow[d,"c_{2}"]\\
				W(L_{1}) \arrow[rr,"c_{1}"]  &  &W(L)
			\end{tikzcd}.
\end{equation}
Note that in the above diagram $U_{1}$ is mapped to $W(L)$ homeomorphically. Without lose of generality, we can assume that the map $U_{2} \rightarrow W(L)$ is the identity onto its image. Hence from the commutativity of the above diagram, it follows that the homeomorphism $U_{1} \hookrightarrow W(L_{1}) \rightarrow W(L)$ is the plumbing homeomorphism $\phi_{s}$ onto its image. Consider the following diagram
	\begin{equation*}
	\begin{tikzcd}
		U_{1} \arrow[d,hookrightarrow] \arrow[r,"\phi_{s}"] &  	U_{2} \arrow[r,hookrightarrow]  & W(\Gamma_{2}) \arrow[d] \arrow[r,"\approx"] & W(L_{2})\arrow[rdd,bend left,"c_{2}"]&&\\
		W(\Gamma_{1}) \arrow[rr] \arrow[rd,"\approx",bend right] & & W(\Gamma)\arrow[rrd,dashed,"!\exists \psi"]&&&\\
		&W(L_{1}) \arrow[rrr,"c_{1}"]&&&W(L)  
	\end{tikzcd}.
\end{equation*}
Using the homeomorphism constructed in \eqref{PushOut3}, we can assume that $U_{i} \hookrightarrow W(\Gamma_{i}) \rightarrow W(\Gamma)$ is the identity onto its image, for $i=1,2$. Hence, by the above consideration $U_{1} \hookrightarrow W(\Gamma_{1}) \rightarrow W(L_{1}) \xrightarrow{c_{1}} W(L)$ is the plumbing homeomorphism $\phi_{s}$ onto its image. The commutativity of the outer diagram follows as a result. Note that the homeomorphism $\phi_{s}$ is self-inverse and satisfies $\phi_{s} \circ \phi_{s}= \operatorname{id}$. Hence, constructing $W(L)$ or $W(\Gamma)$ via the homeomorphism
$\phi_{s}^{-1}: U_{2} \rightarrow U_{1}$ preserves the commutativity of the above diagram. The universal property of push-outs yields a unique morphism $\psi:W(\Gamma) \rightarrow W(L)$. Since $W(\Gamma_{i}) \rightarrow W(L)$ is a homeomorphism onto its image for $i=1,2$, the map $\psi$ is a homeomorphism.

In the plumbing construction of $W(\Gamma)$, a basis for the second homology group is given by $H_{2}(W(\Gamma))\cong \bigoplus_{v_{j} \in \Gamma} \mathbb{Z}[S_{j}]$, where $S_{j}$ is the zero section of the disk bundle associated with the vertex $v_{j}$. On the other hand, let $[D^{2}_{j} \cup D^{4}]$, for $K_{j} \in L$, denote the homology classes of the attached 2-handles. A basis for the second homology group is given by $H_{2}(W(L))\cong \bigoplus_{K_{j} \in L} \mathbb{Z}[D^{2}_{j} \cup D^{4}]$, and the above homeomorphism induces an isomorphism between the second homology groups which identifies the two bases.

We conclude this section, with two lemmas. The following technical lemma shows that forming a boundary circle sum of two $4$-manifolds $W_{1}$ and $W_{2}$ is topologically equivalent to attaching a $1$-handle to the disjoint union of $W_{1}$ and $W_{2}$ and then attaching a $2$-handle to the resulting space at an appropriate position. 

\begin{lemma}\label{Handle=Boundarysum}
Let $W_1$ and $W_2$ be $4$-manifolds. For each $i=1,2$, let $\lambda_i\subset \partial W_i$ be a circle with a tubular neighbourhood $V_i\subset\partial W_i$, and let $\phi \vert:V_1\rightarrow V_2$ be a homeomorphism. Let $W_1\ssum W_2$ denote the boundary circle sum obtained by extending $\phi$ to half-tubular neighbourhoods $U_i$ of $\lambda_i$ for $i=1,2$. The topological space $W_1\ssum W_2$ is homeomorphic to the space obtained by attaching a $1$-handle to $W_1\sqcup W_2$ and then attaching a $2$-handle to the resulting space along an appropriately framed unknot.
\end{lemma}
\begin{proof}

	Let $W=W_1\ssum W_2$
	be the boundary circle sum along the unknots $\lambda_i\subset\partial W_i$ for $i=1,2$. Since $\lambda_i$ is an unknot in $\partial W_i$, there is a half-tubular neighbourhood in which $\lambda_i=S^1\times\{0\}\subset S^1\times D^2\subset\partial W_i$.
	Let $V_i:=U_{i}\cap \partial W_{i} \approx S^1\times D^2$
	be a solid torus tubular neighbourhood of $\lambda_i$ in $\partial W_i$, and let $U_{i}\approx V_i\times[0,1]\approx D^2\times S^1\times[0,1]$
	be a half-tubular neighbourhood of $\lambda_i$ in $W_i$. The meridian of $V_i$ is $\mu_i=\partial D^2\times\{*\}\subset \partial V_i$.
	Any homeomorphism $\phi \vert: V_{1} \rightarrow V_{2}$ sends a meridian to a meridian, up to orientation, and extends uniquely to a homeomorphism $\phi:U_{1} \rightarrow U_{2}$, i.e.,
	up to isotopy, $\phi$ is determined on tubular neighbourhoods with an integer twist in the longitudinal direction. Write that twist as $a\in\mathbb{Z}$.
	
	The circle sum is obtained by deleting the interiors of $U_1,U_2$ and identifying the remaining boundary solid tori $V_1,V_2$ via $\phi$. Thus the boundary circle sum with respect to $\phi$ is given by
	\begin{align*}
		W_1\ssum W_2
		\approx
		(\overline{W_1 \setminus U_1})\cup_\phi (\overline{W_2 \setminus U_2}),
	\end{align*}
	where $\phi$ identifies the boundary tori by sending meridian to meridian.
	
	Start with $W_1\sqcup W_2$. Attach a $1$-handle $h^1$ along two $3$-balls $B_i\subset V_i\subset\partial W_i$. This connects the two summands. In the new boundary, the two unknots $\lambda_1,\lambda_2$ are joined by the core arc of the $1$-handle, producing a knot $K:=\lambda_1\#\lambda_2$
	in the boundary after the $1$-handle is attached. Since each $\lambda_i$ is an unknot, this connected-sum knot $K$ is again an unknot.
	
	Attach a $2$-handle $h^2$ along $K$ with framing $a$. The pair $h^1\cup h^2$ is exactly the handlebody that replaces the two half-tubular neighbourhoods $U_1,U_2$. Therefore	$h^1\cup h^2 \approx	U_1\cup_\phi U_2$.
	
	Outside the two half-tubular neighbourhoods, the two constructions are identical: both leave $\overline{W_1\setminus U_1}$ and $\overline{W_2 \setminus U_2}$ unchanged. Inside the neighbourhoods, the circle-sum gluing is homeomorphic to the result of attaching the $1$-handle and then the $2$-handle along the framed unknot $K=\lambda_1\#\lambda_2$. Hence, we obtain
	\begin{align*}
		W_1\ssum W_2
		\approx
		\left((W_1\sqcup W_2\cup) h^1\right)\cup h^2.
	\end{align*}
\end{proof}

Before proceeding to the final lemma of this section, we introduce some necessary terminology. Let $E \rightarrow S^{2}$ be an $S^{1}$-bundle and $U \subset E$ a trivialising neighbourhood. Recall that $U \approx D^{2} \times S^{1}$ is a solid torus. The boundary of $D^{2}$, which is a contractible in $U$ is referred to as the meridian, and the circles $\{\ast\} \times S^{1} $ are called the fibres. The core of solid torus is the circle $\{0\} \times S^{1}$.
Note also that the boundary circle sum was constructed via a push-out diagram. Hence, we have induced homomorphisms $H_2(W_i) \to H_2(W_1 \ssum W_2)$ for $i=1,2$. 

\begin{lemma}\label{Boundarysum=Plumbing}
  Consider $W_1=W_{1}(\Gamma_1)$ and $W_{2}=W(\Gamma_2)$ and their boundary circle sum along the $S^1$-fibres $\lambda_{1}$ and $\lambda_{2}$ corresponding to selected vertices of $\Gamma_{1}$ and $\Gamma_{2}$, respectively.  Assume the gluing homeomorphism along the tori sends the meridian class $\mu_{1}$ to $-\mu_{2}$  and the fibre class $\lambda_{1}$ to $\lambda_{2}+a\mu_{2}$. Then there is a orientation preserving homeomorphism 
  \(
     W_{1} \ssum W_{2} \to W(\Gamma) 
  \)
where $\Gamma$ is obtained from $\Gamma_{1}$ and $\Gamma_{2}$ by connecting a new vertex of genus $0$ and label $a$ to the pair of selected vertices in $\Gamma_{1}$ and $\Gamma_{2}$ via a positive and a negative edge, respectively.

Moreover, this homeomorphism is natural in the sense that the induced isomorphism on the second homology identifies the images of elements of the plumbing bases of $H_2(W_1)$ and $H_2(W_2)$ with the corresponding basis elements in $H_2(W)$.
\end{lemma}
\begin{proof}

  Let $E \rightarrow S^{2}$ be a disk bundle with Euler number $a$, and let $U^{E}_{i}(\approx D^{2} \times D^{2} ) \subset E$ be trivialising neighbourhoods, for $i=1,2$. Note that $E$ can be obtained by gluing $U_{1}^{E}$ and $U_{2}^{E}$ along their boundaries, i.e., $E \approx U_{1}^{E} \cup_{\theta} U_{2}^{E}$, where the homeomorphism $\theta$ is given by
  \begin{align*}
    \theta:D^{2} \times S^1 &\rightarrow D^2 \times S^{1}\\
    (re^{is},e^{it}) &\mapsto (re^{i(-at+s)},e^{-it}).
  \end{align*}  
   
  Furthermore, let $U_{i} \subset W_{i}$ be trivialising neighbourhoods of disk bundles associated with the selected vertices with plumbing homeomorphisms $\tilde{\phi}_{+}:U_{1} (\approx D^{2} \times D^{2}) \rightarrow U_{1}^{E}(\approx D^{2} \times D^{2})$ given by $(r e^{is},r' e^{is'}) \mapsto (r' e^{is'},r e^{is})$, and $\tilde{\phi}_{-}:U_{2}(\approx D^{2} \times D^{2}) \rightarrow U_{2}^{E}(\approx D^{2} \times D^{2})$ given by $(r e^{is},r' e^{is'}) \mapsto (r' e^{-is'},r e^{-is})$. The maps $\tilde{\phi}_{+}$ and $\tilde{\phi}_{-}$ extend to maps $\phi_{+}:U_{1} \rightarrow E$ and $\phi_{-}:U_{2} \rightarrow E$. Since the map $\phi_{+}$ restricted to the image of $\partial U_{1}^{E}$ in $E$ agrees with the map $\phi_{-}$ restricted to the image of $\partial U_{2}^{E}$ in $E$, we obtain a map $\phi_{+} \cup \phi_{-}:U_{1} \sqcup U_{2} \rightarrow E $.

		 The plumbed $4$-manifold corresponding to the graph $\Gamma$ is, up to homeomorphism, the following push-out

\begin{equation}\label{PushOut1}
	\begin{tikzcd}
		U_{1} \sqcup U_{2}\arrow[d,hookrightarrow,"i"] \arrow[r,"\phi_{+} \cup \phi_{-}"] & \arrow[d]  E \approx	(U_{1}^{E} \cup_{\theta} U_{2}^{E})    \\
		W_{1} \sqcup W_{2}  \arrow[r,"c"] &  W(\Gamma) 
	\end{tikzcd}.
      \end{equation}
Let $i=1,2$. We define the map $c_{i}:W_{i}  \hookrightarrow W_{1} \sqcup W_{2} \xrightarrow{c} W(\Gamma)$. Since $U_{1}$ and $U_{2}$ are mapped to $W(\Gamma)$ homeomorphically. However, without loss of generality, from commutativity it follows that $c_{1} \circ i$ keeps the orientations of the basis and fibre, while $c_{2} \circ i$ reverse them. As a result, it follows that $c_{1}$ keeps the orientations of the fibres and the basis, while $c_{2}$ reverses them.

Let $\phi:V_{1} \rightarrow V_{2}$ be the gluing homeomorphism described in the statement of the lemma, between tubular-neighbourhoods of $\lambda_{i} \subset V_{i}$ in $\partial W_{i}$, for $i=1,2$. The homeomorphism $\phi$ is given by
\begin{align*}
	\phi:S^{1} \times D^{2} &\rightarrow S^{1} \times D^{2}\\
	(e^{it},re^{is}) &\mapsto (e^{it},re^{i(at-s)}).
\end{align*}

Since, in the case we study, a half-tubular neighbourhood of $\lambda_{i}$ in $W_{i}$ is always a collar of $V_{i}$, we can glue $W_{1}$ and $W_{2}$ using the homeomorphism $\phi$, and the result is homeomorphic to the boundary circle sum. Now, we consider the following diagram
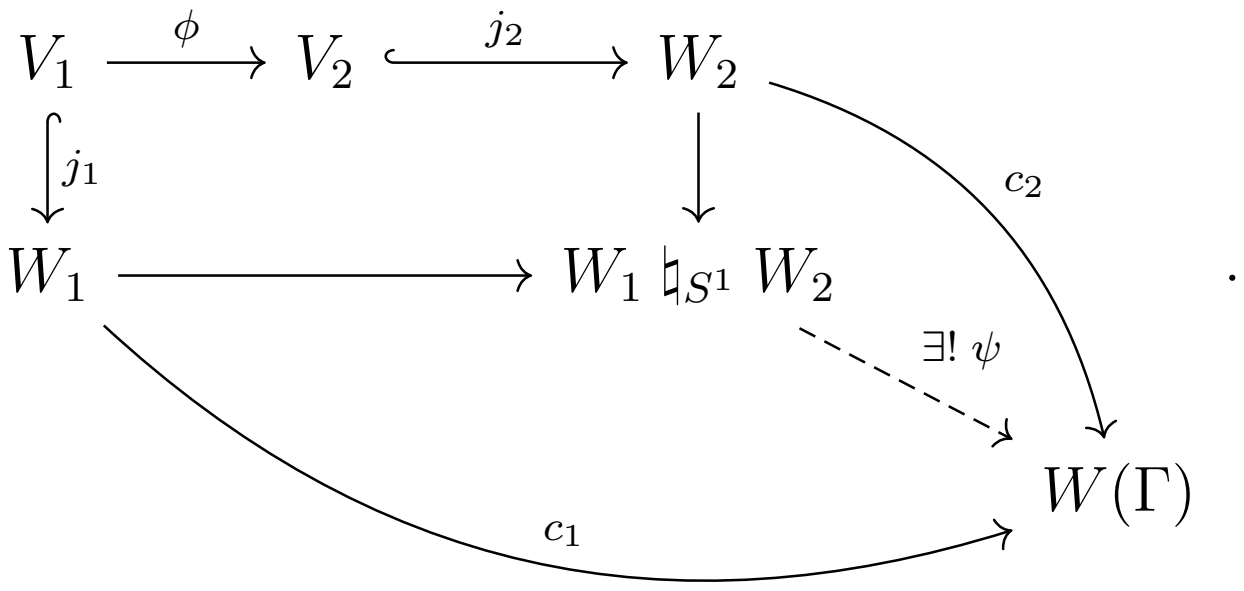
\begin{equation*}
	\begin{tikzcd}
		V_{1} \arrow[d,hookrightarrow,"j_{1}"] \arrow[r,"\phi"] &  	V_{2} \arrow[r,hookrightarrow,"j_{2}"]  &W_{2} \arrow[d] \arrow[rdd,bend left,"c_{2}"] &  \\
		W_1 \arrow[rr] \arrow[rrrd,bend right,"c_{1}"] & & W_{1} \ssum W_{2} \arrow[rd,dashed,"\exists! \; \psi"]& \\
		&&&W(\Gamma)
	\end{tikzcd}.
\end{equation*}
We still need to show that the outer diagram commutes. For this we note, that by construction both $c_{1} \circ j_{1}$ and $c_{2} \circ j_{2} \circ \phi$ send $V$ to to a splitting torus of the disc bundle $E \to S^2$  corresponding to the new vertex with Euler number $a$. Hence, we may assume that $V_i=(\partial D^2) \times D^2 \subset D^2 \times D^2 \approx U_i$ for $i=1,2$. With the above description of gluing and plumbing homeomorphisms for $(e^{it},re^{is}) \in S^{1} \times D^{2}$, we have $\theta \circ \phi_{+}(e^{it},re^{is})=\theta (re^{is},e^{it})=(r e^{i(-at+s)},e^{-it})$. On the other hand, we have $\phi_{-}\circ \phi(e^{it},re^{is})=\phi_{-}(e^{it},re^{i(at-s)})=(re^{i(-at+s)},e^{-it})$. Hence, we obtain $\theta \circ \phi_{+}\vert_{V_{1}}= \phi_{-}\circ \phi$, and the commutativity follows as a result. 

The universal property of push-outs implies that there exists a unique map $\psi:W_{1} \ssum W_{2} \rightarrow W(\Gamma)$ that makes the above diagram commutative. Let $H_{i} \subset W_{i}$ be a half-tubular neighbourhood of $V_{i}$. Since the restriction map $c_{i} \vert_{W_{i} \setminus H_{i}}$ is a homeomorphism for $i=1,2$, the map $\psi$ is also a homeomorphism.

 As mentioned, the map $c_{1}$ keeps the orientations of the fibres and the basis, while $c_{2}$ reverses them. It follows that $c_{1} \circ j_{1}$ keeps the orientation of the fibre and the base; from commutativity it follows that $c_{2} \circ j_{2} \circ \phi$ also leaves the orientations unchanged As a result, it follows that the homeomorphism $\psi$ induces an isomorphism on the second homology that identifies the images of elements of the plumbing bases of $H_2(W_1)$ and $H_2(W_2)$ with the corresponding basis elements in $H_2(W)$.
	 
\end{proof}

We also have the following version for plumbed $3$-manifolds. 
\begin{lemma}\label{sum=3Plumbing}
Take two plumbed $3$-manifolds $M_{1}$ and $M_{2}$ corresponding to graphs $\Gamma_{1}$ and $\Gamma_{2}$. Consider the circle sum of $M_{1}$ and $M_{2}$ along the $S^1$-fibres $\lambda_{1}$ and $\lambda_{2}$ corresponding to selected vertices of $\Gamma_{1}$ and $\Gamma_{2}$, respectively.  Assume the gluing homeomorphism along the tori sends the meridian class $\mu_{1}$ to $-\mu_{2}$  and the fibre class $\lambda_{1}$ to $\lambda_{2}+a\mu_{2}$. Then, the circle sum $M_{1} \csum M_{2}$ is homeomorphic to the plumbed $3$-manifold of the graph obtained from $\Gamma_{1}$ and $\Gamma_{2}$ by connecting a new vertex of genus $0$ and label $a$ to the pair of selected vertices in $\Gamma_{1}$ and $\Gamma_{2}$ via a positive and a negative edge, respectively.
\end{lemma}
\begin{proof}
  This follows directly from Lemma~\ref{Boundarysum=Plumbing}, since the boundary circle sum connects the two boundaries via the corresponding ordinary circle sum. Alternatively, this follows from \cite[§5]{zbMATH03870229}
\end{proof}

\subsection{Links of toric surface singularities}
\label{sec:links-cycl-quot}
For coprime positive integers $p$ and $q$ consider the $2$-dimensional polyhedral cone $\sigma \subset \RR^2$ spanned by $(0,1)$ and $(p,-q)$. Let us write $N$ for the lattice $\ZZ^2 \subset \RR^2$ and $M=\Hom(N,\ZZ)$ for the dual lattice. Then $\sigma$ together with $N$  encodes the  quotient 
\[\CC^2/\left\langle \left(
    \begin{smallmatrix}
      \xi_p & 0\\
      0& \xi_p^{q}
    \end{smallmatrix}
  \right)\right\rangle\]
as a complex affine toric surface, where $\xi_p$ denotes a primitive $p$th root of unity. Let $T_\CC =(\CC^*)^2=\spec \CC[M]$ be the acting algebraic torus and $T=(S^1)^2 \subset T_\CC$ the corresponding compact torus. It follows that $N$ can be identified with the group of one-parameter subgroups of $T$ or equivalently with $H_1(T,\ZZ)$.

The image  of the origin in our quotient is a a singular point and the type of this cyclic quotient singularity is usually denoted by $\sfrac{1}{p}(1,q)$.
If we are interested in local link and a symplectic filling of that link, then we may consider a $T_\CC$-equivariant embedding $X_\sigma \subset \CC^n$ and the intersection $W$ with a small closed ball around the singular point $0$. The boundary of this intersection is by definition the link of $(X_\sigma, 0)$. In order to obtain a smooth filling, we may resolve the singularity and consider the preimage $\tilde W$ of $W$ under the resolution morphism.  Then $\tilde W$ is a regular neighbourhood of the configuration of exceptional curves in the resolution. Moreover, by e.g. \cite[§8]{zbMATH03870229} $\tilde W$ is homeomorphic to the $4$-manifold obtained by plumbing according to the dual intersection graph of the exceptional curves of the resolution and the link is the corresponding plumbed $3$-manifold. Under this homeomorphism the exceptional curves themselves are being identified with the $0$-sections of the disc bundles in the plumbing construction or with the bases of the $S^1$-fibrations in the $3$-dimensional plumbing construction.

Since $X_\sigma$ is toric, a resolution can be given by a fan $\Sigma$ refining $\sigma$. The rays of a $2$-dimensional fan are naturally ordered. The primitive ray generators can be calculated via the Hirzebruch-Jung continued fraction expansion \(\sfrac{p}{q}=[a_1,\ldots,a_r]\) as $v_i=(p_{i},-q_{i})$ for $i=0,\ldots,r+1$ with $p_0=1$, $q_0=0$ and $\sfrac{p_i}{q_i}:=[a_1,\ldots,a_i]$ for $i=1,\ldots,r$, see \cite[§10.2]{zbMATH05934474}. We can recover $a_i$ from the ray generators by the equation
\begin{equation}
  \label{eq:selfintersection-formula}
  v_{i-1}+v_{i+1}=a_iv_i
\end{equation}
 All exceptional curves $E_1, \ldots, E_r$ have genus $0$ and  correspond to the additional rays in $\Sigma$ generated by any of the elements $v_1,\ldots,v_r$. Two rays are adjacent  if and only if the corresponding exceptional curves intersect.  Hence, the dual intersection graph is a chain with $r$ vertices. Moreover, the self-intersection number can also be obtained from the continued fraction expansion as $-a_i$.

Consider a plumbing graph which is a chain of vertices all having genus $0$. Then we may split the corresponding $3$-manifold along tori $T_0,\ldots,T_r$ as follows.
\[
(D^2 \times S^1)  \; \cup_{T_0} \;  (A_1 \times S^1) \cup_{T_1} \;\ldots \; \cup_{T_{r-1}} (A_r \times S^1)\; \cup_{T_r} \; (D^2 \times S^1).
\]
Here, $A_i \cong I\times S^1$ denotes an annulus and the $S^1$-factor always corresponds to the fibre direction and $D^2 \times S^1$ is a tubular neighbourhood of a fibre in each of the two final $S^1$-fibrations in the plumbing construction, see \cite[§5]{zbMATH03870229}.

Since the resolution was chosen to be torus equivariant also the pieces of the plumbing construction and the splitting tori in the $3$-dimensional plumbing can be assumed to be $T$-invariant. Hence, we obtain a canonical identification (up to the choice of a base point) of $T$ with each of the splitting tori.  Let $\lambda_1, \ldots, \lambda_r \in N$ be the one-parameter subgroups corresponding to the $S^1$-fibres over the exceptional curves $E_1 \ldots E_r$. Let $\mu_1, \mu_{r} \in N$ be the meridians of the tubular neighbourhoods of fibres in the $S^1$-fibrations corresponding to the two end vertices. In other words, we consider the one-parameter subgroups of $T_0$ and $T_r$ corresponding to the boundary of the $D^2$-factor.

Now, the one-parameter subgroup $\lambda_i$ of $T_{i-1}=T_{i} =T$ corresponding to a fibre of $A_i \times S^1$ will fix $A_i\subset E_i$ pointwise. On the other hand, by \cite[§3.1]{zbMATH00447302} the (primitive) one-parameter subgroups fixing $E_i$ pointwise is precisely the ray generator $v_i$. Hence, we have $\lambda_1=v_1, \ldots \lambda_r=v_r$. Moreover, our plumbing construction the ($T$-invariant) intersection of one of the toric prime divisors of $X_\sigma$ with the link can be considered be an $S^1$-fibre over either $E_1$ or $E_r$, respectively, since these are the only exceptional curves, which intersect the strict transforms of the toric prime divisors. Now, the meridian of that fibre, considered as a one-parameter subgroup of either $T_0$ or $T_r$ will fix the fibre pointwise. Again, the one-parameter subgroups which fix the toric prime divisors pointwise are $v_0$ and $v_{r+1}$, respectively. Hence, we have $v_0=\mu_1$ and $v_{r+1}=\mu_r$.

 Summarising the above we obtain the following statement which is essentially contained in \cite{zbMATH05788162}. 
 \begin{proposition}
   \label{prop:meridians-longitudes}
   Let $v_0,\ldots,v_{r+1} \in N$ be the ordered ray generators of a toric resolution of singularities for $X_\sigma$. Consider the corresponding plumbing construction for the link. Let $\lambda_1, \ldots, \lambda_r$ be the one-parameter subgroups corresponding to the $S^1$-fibres over the exceptional fibre $E_1 \ldots E_r$ and let $\mu_1$ and $\mu_{r}$ be the meridians of the tubular neighbourhoods of fibres in the $S^1$-fibrations corresponding to the two end vertices. Then we have
   \[
     (\mu_1,\lambda_1,\ldots,\lambda_r,\mu_{r})=(v_0,v_1,\ldots,v_r,v_{r+1}).
   \]
\end{proposition}

\subsection{Contact structures on lens spaces and their fillings}
\label{sec:cont-struct-lens}
First, we recall one of the main results of \cite{zbMATH01533625}. We consider a lens space $L(p,q)$ with continued fraction expansion $\sfrac{p}{q}=[a_1,\ldots,a_r]$ and associated plumbing graph
\begin{equation}
  \label{eq:dynkin-chain}
  \dynkin[labels={-a_1,-a_2,-a_n}]A{**.*} 
\end{equation}
In \cite[§4.6.2]{zbMATH01533625} Honda explicitly constructs (via Lengendrian surgery) different Stein structures on the plumbed 4-manifold $W^+$ corresponding to the graph in (\ref{eq:dynkin-chain}). This Stein structure induces a contact structure on the boundary of $W^+$, which, by construction, is the lens space $L(p,q)$. Let us identify $H^2(W^+)$ with $\Hom(H_2(W^+),\ZZ)$. A basis of $H_2(W^+)$ is given by the classes $e_1,\ldots,e_n$ of the spheres given as zero-sections of the disc bundles corresponding to the vertices of the plumbing graph. Let us denote the dual basis in $H^2(W^+) \cong \Hom(H_2(W^+),\ZZ)$ by $e_1^*,\ldots,e_n^*$. In this setup we are interested in the first Chern class $c_1(J) \in H^2(W^+)$. Expressed in our basis this is a vector
\[
  r=(\langle c_1(J), e_1 \rangle, \ldots, \langle c_1(J), e_n \rangle).
\]
We will refer to $r$ as an \emph{rotation vector} and to its entries as \emph{rotation numbers}. By \cite{zbMATH01054508} two Stein structures on $W^+$ induce the same contact structure on the boundary if and only if their first Chern classes and therefore their rotation vectors coincide. Honda then arrives at the following classification result.
\begin{theorem}[{\cite{zbMATH01533625}}]
  \label{thm:honda}
  Given a lens space $L(p,q)$ with continued fraction expansion  $p/q=[a_1,\ldots,a_n]$. 
  There is a one-to-one correspondence between tight contact structures up to isotopy and the set of admissible rotation vectors
  \[
    R=\{(r_1,\ldots,r_n) \mid \forall_i \colon 2-a_i \leq r_i \leq a_i-2,  (a_i-r_i) \in 2\ZZ\} \subset \ZZ^n.
  \]
\end{theorem}
For an admissible rotation vector $r \in \ZZ^n$ we denote the corresponding contact structure by $\xi_r$.
There are two distinguished rotation vectors $\rmax=(a_1-2,\ldots,a_n-2)$ and $\rmin=-\rmax$. The corresponding contact structures are both contactomorphic to the standard contact structure on the lens space.
\begin{definition}
  Given an admissible rotation vector $(r_1,\ldots,r_n)$ and $1 \leq i \leq n$ for a lens space $M=L(p,q)$ with
$\sfrac{p}{q}=[a_1,\ldots,a_n]$, we define the corresponding \emph{break-and-flip operation} 
  \[
   \operatorname{bf}^\pm_{i}(r_1,\ldots,r_n) := (r_1,\ldots,r_{i-1},\pm(a_i-2),-r_{i+1},\ldots,-r_n)
  \]
The position $i$ is called the \emph{breaking point}. Then we consider the parts $r'=(r_1,\ldots,r_{i-1})$ and $r''=(-r_{i+1},\ldots,-r_n)$ as rotation vectors of lens spaces $M'$ and $M''$ corresponding to the plumbing graphs 
 \begin{equation*}
   \dynkin[labels={-a_1,-a_2,-a_{i-1}}]A{**.*} \quad\text{ and }\quad \dynkin[labels={-a_{i+1},-a_2,-a_r}]A{**.*}
 \end{equation*}
 We call $(M',\xi_{r'})$ and  $(M'',\xi_{r''})$ the \emph{pieces} of $(M,\xi_r)$ under the break-and-flip operation. 
 The isotopy classes of the $S^1$-fibres in the plumbing construction of $M'$ and $M''$ corresponding to the $(i-1)$th and $(i+1)$th vertex of the original graph are called the \emph{breaking edges} of the operation.
 
 More generally, a sequence of $\ell$ break-and-flips applied to a rotation vector $r$ results in at most $\ell$ different breaking points and $\ell+1$ pieces (it can be less if breaking points coincide).

 Given a rotation vectors $r$ one can find sequences of break-and-flip operations transforming $r$ to $\rmax$ and $\rmin$.  We call the minimal possible length of such a  sequence the \emph{complexity} of $r$ or $\xi_r$, respectively.    
\end{definition}

 \begin{remark}
   Complexity-$0$ contact structures are precisely the standard structures $\xi_\rmax$ and $\xi_\rmin$. Complexity-$1$ structures correspond to rotation vectors of the form
    \[r=\pm(2-a_1,\ldots,2-a_{i-1},r_i,a_{i+1}-2,\ldots,a_n-2).\] 
  \end{remark}

  \begin{remark}
    The minimal sequence of break-and-flip operations in the definition of the complexity is not necessarily unique. Not even in the case of complexity $1$. E.g. for the lens space $L(17,7)$ with continued fraction expansion $\sfrac{17}{7}=[3,2,4]$ applying $\operatorname{bf}^-_{1}$,  $\operatorname{bf}^-_{2}$ or  $\operatorname{bf}^-_{3}$  to the rotation vector \((-1,0,2)\) results in $\rmin$ in each case. 
  \end{remark}

  The minimal symplectic fillings for the standard contact structures on lens spaces where classified by Lisca in \cite{zbMATH05216373}. All these fillings can be, in fact, realised as Milnor fibres of the corresponding cyclic quotients singularity, see \cite{zbMATH05788162}. The results of \cite{zbMATH07618817} show that every filling of a tight contact structure on a lens space is diffeomorphic to a filling of the standard structure. Moreover, fillings of a given non-standard tight contact structure are composed out of fillings of standard structures on ``smaller'' lens spaces.

  We rephrase Theorem~3.1. and 3.2. in \cite{zbMATH07618817} using our terminology.
  \begin{theorem}
    \label{thm:etnyre-roy}
    Given a lens space $M$ and an admissible rotation vector $r \neq \rmin,\rmax$. Then for $(M,\xi_r)$ we choose a break-and-flip operation $\operatorname{bf}_i^\pm$ on $r$. Let $(M_1, \xi_1)$ and $(M_2,\xi_2)$ be the pieces  and consider corresponding fillings $W_1$ and $W_2$. Then we take the boundary circle sum \( W = W_1 \ssum W_2\) along the breaking edges. For an appropriate choice of framings (essentially determined by the label $-a_i$) the result will be diffeomorphic to a minimal symplectic filling of $(M,\xi_r)$. Moreover, every minimal symplectic filling can be obtained in this way.
  \end{theorem}
  \begin{proof}   
   Consider the fillings $W_{1}$ and $W_{2}$ of the lens spaces $M_{1}:=L(p,q)$ and $M_{2}:=L(p',q')$, respectively. In \cite[Construction 1.20]{zbMATH07618817}, we first attach a $1$-handle to $W_{1} \sqcup W_{2}$, such that the boundary of the resulting space is the connected sum $M_{1} \# M_{2}$. A $2$-handle with framing $-a_{i}$ is attached to a half-tubular neighbourhood of the connected sum of the cores of the Heegaard tori in each of the lens spaces. Note that we attach the $1$-handle such that the connected sum of the cores of the Heegaard tori  in $M_{1} \# M_{2}$ is an unknot that has linking number $+1$ with the fibber over the vertex labelled with $-a_{i-1}$ and linking number $+1$ with the fibre over the vertex labelled with $-a_{i+1}$. Lemma \ref{Handle=Boundarysum}, shows that the resulting space is a boundary circle sum, which we denote by $W_{1} \ssum W_{2}$. Hence, according to the map defined in \cite[Construction 1.20]{zbMATH07618817}, the boundary connected sum $W_{1} \ssum W_{2}$ is a minimal symplectic filling of $(M,\xi)$.

 We still need to show that every minimal symplectic filling of $(M,\xi)$ can be obtained as described above.
 Let $W$ be a minimal symplectic filling of the lens space $(M,\xi)$ obtained by Legendrian surgery on the chain $\mathcal{C}=\{L_{1}, \cdots , L_{n}\}$ of Legendrian unknots. Note that each contact structure on $M$ can be obtained in this way. According to \cite{zbMATH07618817}, a Legendrian unknot is called both negatively and positively stabilised if in our notation the rotation number satisfies $2-a_{i}<r_{i}<a_{i}-2$. Assume that there is a Legendrian unknot $L_{i} \in \mathcal{C}$ that has been stabilised both positively and negatively. Furthermore, note that stabilising a Legendrian knot, either positively or negatively, does not change the isotopy type of the underlying topological knot, although it does change the Legendrian isotopy type of the knot. The surjectivity of the map in \cite[Theorem 3.1]{zbMATH07618817} implies that there are at least two fillings $W_{1}$ and $W_{2}$ of the lens spaces $(M_{1}, \xi_{1})$ and $(M_{2},\xi_{2})$, respectively, such that $W$ is a boundary circle sum of $W_{1}$ and $W_{2}$. Here,  $M_{1}$ and $M_{2}$ denote the pieces of $M$ obtained by the break-and-flip operation at the $i$th vertex.

The other possible case is that every Legendrian unknot is either only positively or only negatively stabilised, i.e., its rotation number is either the maximum or the minimum of the admissible values, but the underlying contact structure is not the standard one. Theorem 3.2 in \cite{zbMATH07618817} implies that there is a subset $\mathcal{C}'=\{L_{k}, \cdots, L_{k+l}\} \subset \mathcal{C}$ (a so-called inconsistent subchain)  such that, for a given minimal filling $W$ of $(M,\xi)$, there exists at least one Legendrian knot $L_{i} \in \mathcal{C}'$ such that there are fillings $W_{1}$ and $W_{2}$ of the pieces of the break-and-flip operation at $i$ with $W \approx W_1 \ssum W_2$.

Strictly speaking we only showed so far that up to \emph{homeomorphism} every minimal symplectic filling can be obtained in this way. However, as observed in \cite[§1.2 and Cor.~5.7]{zbMATH06863466}
it follows from Lisca's results that minimal symplectic fillings of lens spaces are diffeomorphic if and only if they are homeomorphic, i.e. there are no exotic fillings of lens spaces.
  \end{proof}

  \begin{construction}
    \label{cnst:cplx-1-fillings}
    Given a complexity-$1$ contact structure $\xi_r$ on $M=L(p,q)$
    \begin{enumerate}
    \item Choose a break-and-flip operation, such that the result is either $\rmax$ or $\rmin$ and assume $M_1=L(p_1,q_1)$ and $M_2=L(p_2,q_2)$ are the corresponding pieces.
    \item Choose smoothings of the corresponding cyclic quotient singularities $\sfrac{1}{p_1}(1,q_1)$, $\sfrac{1}{p_1}(1,q_1)$ and consider their Milnor fibres $W_1$ and $W_2$. Then we have $M_1 \cong \partial W_1$ and $M_2 \cong \partial W_2$, respectively.
    \item Take the boundary circle sum \( W=W_1 \ssum W_2\) along the breaking edges with appropriate framing, such that $M \cong \partial W$ holds.
    \end{enumerate}
  \end{construction}

  \begin{corollary}
    \label{cor:etnyre-roy-cplx-1}
    If $\xi_r$ is a complexity-$1$ contact structure on a lens space $M$, then Construction~\ref{cnst:cplx-1-fillings} results in a minimal symplectic filling of $(M,\xi_r)$ and up to diffeomorphism any minimal symplectic filling can be obtained in this way.
  \end{corollary}
  \begin{proof}
    First, we observe that if the result of a break-and-flip operation is one of the standard rotation vectors $\rmax$ or $\rmin$, then the pieces carry the standard contact structure.

    By \cite[Thm.~5.1.8]{zbMATH05788162} each filling of the standard structure on $L(p_i,q_i)$ arises as the Milnor fibre of a smoothing of $\sfrac{1}{p_i}(1,q_i)$. Now, the claim follows from Theorem~\ref{thm:etnyre-roy}.
  \end{proof}
 \section{Lens spaces as links at infinity}
 \label{sec:lens-spaces-as-inftylinks}
 Fix $p,q > 0$ and coprime. We write $X^{p,q}$ for the following $\CC^*$-surface. We take the finite quotient of $\CC^2/C_p$ where $C_p \subset \CC^*$ is the cyclic group generated by a primitive $p$th root of unity $\xi_p$  and acts via the matrix
 \begin{equation}
   \label{eq:action-matrix}
   \begin{pmatrix}
     \xi_p&0\\
     0&\xi_p^{-q}.
   \end{pmatrix}
 \end{equation}
The $\CC^*$-action on $\CC^2$ with weights $-1$ and $q$ descends to a $\CC^*$-action on $X^{p,q}$, which we fix.
Note that for  $q \equiv q' \;(\mathrm{mod}\ p)$ the complex surfaces $X^{p,q}$ and $X^{p,q'}$ are isomorphic. Indeed, we just get the usual $\sfrac{1}{p}(1,-q)$ cyclic quotient singularity. However, the fixed $\CC^*$-action will differ for different choices of $q$.

We get a commutative $\CC^*$-equivariant diagram of quotient morphisms
\begin{equation}
  \begin{tikzcd}
  \CC^2 \arrow[r,"\cdot/C_p"] \arrow[d,"\cdot/\CC^*"]& X^{p,q}\arrow[dl,"\pi_{p,q}"]\\
  \CC &
\end{tikzcd}
  \label{eq:quotient}
\end{equation}
Here the horizontal arrow is the quotient morphism of the finite group action and the vertical arrow are the categorical and good quotients with respect to the $\CC^*$-actions.

Restriction to a (large) closed ball gives an $S^1$-equivariant diagram
\begin{equation}
  \begin{tikzcd}
  D^4 \arrow[r,"\theta_{p}"] \arrow[d]& \coinfty{X^{p,q}}\arrow[dl,"\pi_{p,q}"]\\
  D^2 &
\end{tikzcd}
  \label{eq:quotient-core}
\end{equation}
and an analogue one for the link infinity, when passing to the boundaries of $D^4$ and of the compact core. In fact, the homeomorphism type does not depend on the radius of the ball and in particular the link at infinity is homeomorphic to the quotient of the unit sphere by the action of $C_p$ via the matrix \eqref{eq:action-matrix}. The resulting space is the lens space $L(p,-q)$.

We will now consider a construction, which uses the cyclic quotient singularities from above as building blocks. This is most conveniently done using the language of toric varieties. Fix $p,q$ and $p',q'$ coprime and consider the cones
\begin{equation}
  \label{eq:two-max-cones}
  \sigma=\QQ_{\geq 0}(0,1) + \QQ_{\geq 0} (p,q) \text{ and }  \sigma'=\QQ_{\geq 0}(0,-1) + \QQ_{\geq 0} (p',-q')
\end{equation}
in $N=\ZZ^2$. If we consider the complex  toric surfaces $X_\sigma$ and $X_{\sigma'}$ together with the $\CC^*$-action corresponding to the one-parameter subgroup $(-1,0) \in N$, then the resulting $\CC^*$-surfaces are equivariantly isomorphic to $X^{p,q}$ and $X^{p',q'}$ from above. Let us  define the toric surface $X'=X'(p,q;p',q')$ corresponding to the fan
\begin{equation}
\Sigma=\{\sigma,0,\sigma'\}.\label{eq:fan}
\end{equation}
\begin{figure}[h]
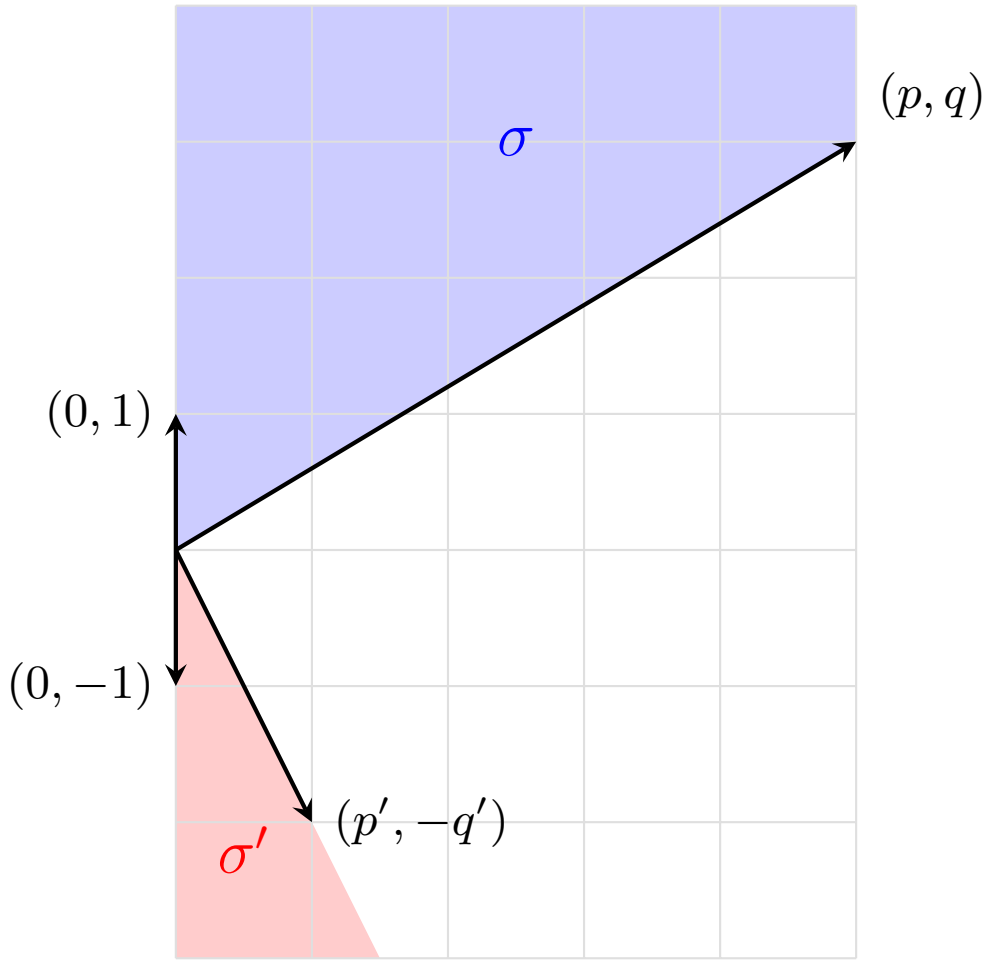

  \centering
  \fanX
  \caption{The fan $\Sigma$ for $X'=X'(5,3;1,2)$}
  \label{fig:fanX1}
\end{figure}
Then the projection to the first coordinate gives a map from $\Sigma$ to the fan of $\PP^1$ corresponding to a toric morphism $\pi \colon X' \to \PP^1$. The preimage of $\QQ_{\geq 0}$ under the projection is $\sigma$ (including its faces) and the preimage of  $\QQ_{\leq 0}$ is $\sigma'$. It follows that the morphism $\pi$ is affine. By construction the morphism $\pi$ is invariant under the $\CC^*$-action corresponding to the one-parameter subgroup $(-1,0)$. Again we consider $X'$ together with the $\CC^*$-action given by $(-1,0)$. Then $X^{p,q}$ and $X^{p',q'}$ are isomorphic to the open charts corresponding to the maximal cones $\sigma$ and $\sigma'$.
We define $X=X(p,q;p',q')$ as the open subvariety \[X:=\pi^{-1}(\PP^1 \setminus \{1\})= X' \setminus \pi^{-1}(1) \subset X'.\]
It is affine and invariant under our fixed $\CC^*$-action. Furthermore, it comes with a $\CC^*$-invariant projection $\pi \colon X \to \PP^1\setminus \{1\} \cong \CC$. Which is the good quotient morphism induced by $\CC[y] \cong \CC[X]^{\CC^*} \subset \CC[X]$. We denote the involution
$z \mapsto \sfrac{1}{\bar z}$ on $\PP^1 \setminus \{1\}$ by $\iota$. We consider the quotient morphisms $\pi_{p,q} \colon X^{p,q}\to \CC$ and $\pi_{p',q'} \colon X^{p',q'}\to \CC$ from (\ref{eq:quotient-core}). 
\begin{lemma}
\label{lem:local-isos}
We have $\CC^*$-equivariant isomorphisms
  \begin{align*}
    \varphi \colon X^{p,q}\setminus \pi_{p,q}^{-1}(1) &\to X\setminus \pi^{-1}(\infty)\\
     \varphi' \colon X^{p',q'}\setminus \pi_{p',q'}^{-1}(1) & \to X\setminus \pi^{-1}(0)
  \end{align*}
  fulfilling $\pi_{p,q}=\pi \circ \varphi$ and $\pi_{p',q'}=\iota\circ \pi \circ \varphi'$.
\end{lemma}
\begin{proof}
  Recall that we had the toric morphism $\pi \colon X' \to \PP^1$.  We then have $\pi^{-1}(\PP^1 \setminus \{\infty\})=X_\sigma \subset X'$ and $\pi^{-1}(\PP^1 \setminus \{0\})=X_{\sigma'} \subset X'$ .  It follows from \cite[§2.2]{zbMATH00447302} that $X_\sigma$ and $X_{\sigma'}$ are the cyclic quotient $X^{p,q}$ and $X^{p',q'}$, respectively. Note that $(-1,0)$ lies in the kernel of the lattice homomorphism $N \to \ZZ$, which induced the toric morphism. It follows, that the corresponding one-parameter subgroup fixes the fibres of $\pi$. On the other hand, $(-1,0)$ has weight
  $-1$ and $q$ on the generators $\chi^{(1,0)}$ and$\chi^{(-q,p)}$, respectively,  of $\CC[X_\sigma]=\CC[\sigma^\vee \cap \ZZ^2]$. Hence, the $\CC^*$-action given by $(-1,0)$ coincides with the one, which we fixed in the definition of $X^{p,q}$.  The restriction $\pi|_{X_\sigma}$ coincides with $\pi_{p,q}$ on $X^{p,q} \cong X_\sigma$. 
  Now, we see that
  \[X \setminus \pi^{-1}(\infty) = X' \setminus \pi^{-1}(\{1,\infty\})\cong X^{p,q} \setminus \pi_{p,q}^{-1}(1).\]
 For $X^{p',q'}$ we may argue essentially the same way up to the involution $\iota$ interchanging $0$ and $\infty$ on $\PP^1$.  We then obtain
 \[X \setminus \pi^{-1}(0) = X' \setminus \pi^{-1}(\{1,0\})\cong X^{p',q'} \setminus \pi_{p',q'}^{-1}(1).\]
\end{proof}
Let us fix an isomorphism $\PP^1\setminus \{1\} \cong \CC$, which sends $0$ to $0$ and $\infty$ to $1$. Under this identification the $\iota$ can be interpreted as an involution on $\CC$ interchanging $0$ and $1$
Consider the line $L$ in $\CC \cong \RR^2$ being fixed by $\iota$ and separating $0$ and $1$. Let $H_0$ and $H_1$ be the two corresponding closed half-space. We cut $X$ along the preimage of $L$
\[
X \quad =\quad  \underbrace{X \cap \pi^{-1}(H_0)}_{=:X_0} \; \cup \; \underbrace{X \cap \pi^{-1}(H_1)}_{=:X_1}.
\]
We also consider the pieces
\begin{align*}
X^{p,q}_0&:=\pi_{p,q}^{-1}(H_0)\\
  X^{p',q'}_0&:=\pi_{p',q'}^{-1}(H_0).
\end{align*}
Then by construction $\varphi$ and $\varphi'$ induce $S^1$-equivariant semialgebraic homeomorphisms
\begin{equation}
  \label{eq:pieces-homeos}
X^{p,q}_0 \cong_s X_0, \quad X^{p',q'}_0 \cong_s X_1,
\end{equation}
which preserve the natural stratification, since they map $\pi^{-1}(L)$ onto $\pi^{-1}_{p,q}(L)$ and  $\pi^{-1}_{p',q'}(L)$, respectively. By Lemma~\ref{lem:link+core-welldefined} it follows that, we have $S^1$-equivariant homeomorphisms
\begin{equation}
  \label{eq:co-pieces-homeos}
\coinfty{X^{p,q}_0} \approx \coinfty{X_0} \qquad \coinfty{X^{p',q'}_0} \approx \coinfty{X_1}
\end{equation}
inducing homeomorphisms on the respective strata
\begin{equation}
  \label{eq:co-gluing-homeos}
  V:=\coinfty{\pi^{-1}(L)} \approx \coinfty{\pi^{-1}_{p,q}(L)} \approx \coinfty{\pi^{-1}_{p',q'}(L)}.
\end{equation}
\begin{proposition}
  \label{prop:gluing-construction}
  With the homeomorphisms from (\ref{eq:co-gluing-homeos}) we obtain an $S^1$-equivariant homeomorphism
  \[\coinfty{X} \approx \coinfty{X^{p,q}_0} \cup_{V} \coinfty{X^{p',q'}_0}.\]
\end{proposition}
\begin{proof}
  By construction we have
  \[\coinfty{X} \approx   \coinfty{X_0}  \cup_{V}  \coinfty{X_1}.\]
  Now, the claim follows by applying the homeomorphisms in (\ref{eq:co-pieces-homeos}).
\end{proof}

\begin{theorem}
  \label{thm:circle-sum}
  We can express $\coinfty{X}$ as a circle sum of $\coinfty{X^{p,q}}$ and
  $\coinfty{X^{p',q'}}$, i.e. we have a homeomorphism
  \[\coinfty{X} \approx \coinfty{X^{p,q}} \ssum \coinfty{X^{p',q'}}.\]
  Here, the gluing circle for the sum operation are $\pi_{p,q}^{-1}(y)$ and $\pi_{p',q'}^{-1}(y)$ for some $y \in \partial D^2$ and the gluing homeomorphism is $S^1$-equivariant.
            \end{theorem}
            \begin{proof}

        We start by considering the following commutative diagram.
      \begin{equation*}
  	    \begin{tikzcd}
  		S^{3} \arrow[r,"\rho_p"] \arrow[d,hookrightarrow,"i"] & \lkinfty{X^{p,q}} \arrow[d,hookrightarrow] \\
  		D^4 \arrow[r,"\theta_p"] \arrow[d,"m_{q}"]& \coinfty{X^{p,q}}\arrow[dl,"\pi_{p,q}"]\\
  		D^2 &
  	    \end{tikzcd},
       \end{equation*}
       where $D^4$ is the disc of radius $R$, $S^3$ is its boundary and $m_q(z,w)=z^{q}w$ for $(z,w)\in D^{4}$ and $D^2=m_q(D^4)$.  For fixed \(|z|^2=r\) and \(|w|^2=R^2-r\), we have $|z^q w|^2=|z|^{2q}|w|^2=r^q(R^2-r)$.
  The maximum over $0\le r\le R^2$ occurs at $r=\sfrac{q}{(q+1)}\cdot R^2$. The image of $m_q$ is a disc of radius $R_q=\max_{S^3}|m_q|$.
  Thus $D^2=\{y\in\mathbb C:|y|\le R_q\}$. Let $y=R_q e^{i\theta}$ be a point on the boundary $\partial D^2$. Equality in the maximum occurs precisely when $|z|^2=\sfrac{q}{(q+1)}\cdot R^2$, and $|w|^2=\sfrac{1}{(q+1)}\cdot R^2$.
  Therefore, the equality $z^{q}w=y$ implies that $z=\sqrt{\sfrac{q}{(q+1)}}R \cdot e^{it},$ and $w=\sqrt{\sfrac{1}{(q+1)}}R \cdot e^{i(\theta-qt)}$, for $t\in[0,2\pi).$
  Consequently, we have $$\textstyle m_q^{-1}(y)=
  	\left\{
  	\left(\sqrt{\frac{q}{q+1}}Re^{it},
  	\sqrt{\frac{1}{q+1}}Re^{i(\theta-qt)}\right)
  	\; \middle| \; t\in[0,2\pi)
  	\right\}.$$ It follows that the preimage is a circle on the torus given by $|z|^2=\sfrac{q}{(q+1)}R^2$, $|w|^2=\sfrac{1}{(q+1)}R^2$.  Outside the origin $C_p$ acts freely. Hence under the quotient map this circle is a $p$-to-$1$ cover of its image in $\lkinfty{X^{p,q}}$, which is a circle as well.  Let $B:=H_{1} \cap D^{2}$ and $y \in \operatorname{int}(B) \cap \partial D^2$. 		  	  	
Then we have $(i \circ m_q)^{-1}(B)\approx S^1 \times D^2$ and $m_q^{-1}(B) \approx S^{1} \times D^{2} \times I$ is a  half-tubular neighbourhood of the circle $m_q^{-1}(y)$.
Using the commutativity of the above diagram and the fact that under the quotient map the circle $m_{q}^{-1}(y)$ is $p$-to-$1$ cover of its image show that $\pi_{p,q}^{-1}(B)$ is a half-tubular neighbourhood of the circle $\pi_{p,q}^{-1}(y)$ in $\coinfty{X^{p,q}}$.
We observe that $\coinfty{\pi^{-1}_{p,q}(L)} \approx S^{1} \times D^{2}$. 
  	Hence, gluing $\coinfty{X^{p,q}_{0}}$ and $\coinfty{X^{p',q'}_{0}}$ along the subspace $V:=\coinfty{\pi^{-1}_{p,q}(L)} \approx \coinfty{\pi^{-1}_{p',q'}(L)} \approx S^{1} \times D^{2}$ corresponds to the following push-out diagram 	
\begin{equation*}
  \begin{tikzcd}
    \coinfty{\pi^{-1}_{p,q}(L)} \arrow[d,hookrightarrow] \arrow[r,"\approx"] &  	\coinfty{\pi^{-1}_{p',q'}(L)} \arrow[r,hookrightarrow]  & \coinfty{X^{p',q'}_{0}} \arrow[d]  \\
    \coinfty{X^{p,q}_{0}} \arrow[rr] & & \coinfty{X^{p,q}_{0}} \cup_{	V}\coinfty{X^{p',q'}_{0}}  
  \end{tikzcd},
\end{equation*}
which is by definition a boundary circle sum. The involved homeomorphisms are all $S^1$-equivariant. Hence, $S^1$-orbits are glued to $S^1$-orbits, such that the orientation (given by the action) is preserved.
    \end{proof}

We have \[\partial \coinfty{X^{p,q}} = \lkinfty{X^{p,q}}\cong L(p,-q)\] and similarly
\[\partial \coinfty{X^{p',q'}} = \lkinfty{X^{p',q'}} \cong L(p',-q').\]
We may express
$L(p,-q)$ and $L(p',-q')$, respectively, as graph manifold with plumbing graphs
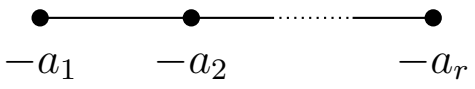
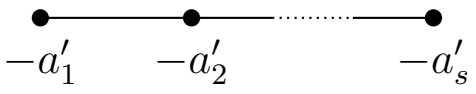
\begin{equation}
  \label{eq:lens-space-graphs}
  \dynkin[labels={-a_1,-a_2,-a_r}]A{**.*} \quad\text{ and }\quad \dynkin[labels={-a'_1,-a_2',-a'_s}]A{**.*}
\end{equation}
where $\modfrac{p}{-q}=[a_1,\ldots,a_r]$ and $\modfrac{p'}{-q'}=[a_1',\ldots,a_r']$.

\begin{lemma}
  \label{lem:isotopic-S1}
Let $y \in \partial D^2$ then $\pi_{p,q}^{-1}(y)$ and $\pi_{p',q'}^{-1}(y)$ are circles $S^1$-equivariantly isotopic to a fibre over the sphere corresponding to the left-most vertex of the plumbing graph.  
\end{lemma}
\begin{proof}
  
  Let $y\in \partial D^2$. For the map $i \circ m_q:S^3\rightarrow D^2_{R_{q}}$, $m_q(z,w)=z^qw$, as defined in the proof of Theorem \ref{thm:circle-sum}, the preimage of a boundary point is a single circle. Note that the radius of the disk $R_{q}=\max_{S^3} |m_q|$.  Then if $y=R_{q}e^{i\theta}$ is a boundary point of the image disk,  the the preimage is the following circle 
  \begin{align*}
(i \circ m_q)^{-1}(y)=
  	\{(
  	\sqrt{\sfrac q{(q+1)}}R\,e^{it},
  	\sqrt{\sfrac1{(q+1)}}R\,e^{i(\theta-qt)})
  	\mid t\in[0,2\pi)\}.
  \end{align*}
 An $S^1$-equivariant (and therefore also $C_p$-equivariant) isotopy $H_s:S^1\rightarrow S^3$, $s\in[0,1]$, is given by
 \begin{align*}
 	H_s(e^{it})=
 	\left(
 	\sqrt{\left(1-\frac{(1-s)^2}{q+1}\right)}\;Re^{it},
 	\;
 	\frac{1-s}{\sqrt{q+1}}\;Re^{i(\theta-qt)}
 	\right).
 \end{align*}
 Now, consider $L(p,q)$ as the link of the cyclic quotient singularity $\theta_{p}$. For the minimal resolution, the coordinate axis $w=0$ meet only the first exceptional curves. It follows that the circle $\pi_{p,q}^{-1}(y)$ up to an isotopy is the fibre over the vertex labelled with $-a_{1}$ in plumbing graph in \eqref{eq:lens-space-graphs}. The claim follows.
  
   \end{proof}

Remember that we have isomorphisms with toric varieties $X^{p,q}\cong X_\sigma$ and $X^{p',q'}\cong X_{\sigma'}$. Hence, we may represent fibres and meridians in the plumbing construction as elements of $N \cong H_1(T,\ZZ)$, where $T=S^1\times S^1$ is the acting torus.
\begin{lemma}
  \label{lem:mu-lambda-basis}
 With this representation the fibres over the spheres corresponding to the left-most vertex in the graphs (\ref{eq:lens-space-graphs}) are given by $\lambda_1=(1,\lceil \sfrac{q}{p} \rceil)$ and  $\lambda_1'=(1,-\lceil\sfrac{q'}{p'} \rceil)$, respectively.

 The meridians of these fibres are given by $\mu_1=(0,1)$ and $\mu_1'=(0,-1)$, respectively, i.e. by one of the primitive ray generators of the corresponding cone.
\end{lemma}
\begin{proof}
  We consider the (toric) minimal resolutions of $X_\sigma$ and $X_{\sigma'}$. Those are given by subdividing $\sigma$ and $\sigma'$, respectively, by introducing new rays, see \cite[§2.6]{zbMATH00447302}.
  In the first step the process described there introduces the rays generated by $\lambda_1$ and $\lambda_1'$, respectively. The end result of the process is a fan, where the two rays are the ones which are adjacent to the rays  generated by $(0,1)$ and $(0,-1)$, respectively, see also Figure~\ref{fig:fantX1}.   Hence, the claim follows from Proposition~\ref{prop:meridians-longitudes}.
\end{proof}

\begin{corollary}
  \label{cor:boundary-plumbing}
  The link at infinity $\lkinfty{X}$ is a lens space. More precisely, it is the plumbed $3$-manifold  corresponding to the graph
  \begin{equation}
    \label{eq:plumbing-infty-link}
    \dynkin[label directions={,,above,,above,,}, o/.style={draw=none, fill=none}, labels={-a_r,-a_1,,-\lceil \sfrac{q}{p} \rceil-\lceil \sfrac{q'}{p'} \rceil,{\_},-a_1',-a_s'}]A{*.*o*o*.*}
  \end{equation} 
\end{corollary}
\begin{proof}
  It follows from Theorem~\ref{thm:circle-sum} and Lemma~\ref{lem:isotopic-S1} that $\lkinfty{X}=\partial \coinfty{X}$ is obtained from $L(p,-q)$ and $L(p',-q')$ a circle sum
  $\lkinfty{X}=L(p,-q) \csum L(p',-q')$ with respect to the fibres corresponding to the left-most vertex in the graphs (\ref{eq:lens-space-graphs}) and the framing given by the $S^1$-action.  With the longitude and meridian from Lemma~\ref{lem:mu-lambda-basis} we have \[(-1,0)=-\lambda_1 + \lceil \sfrac{q}{p} \rceil \mu_1 = -\lambda'_1 + \lceil \sfrac{q'}{p'} \rceil \mu'_1\]
  The transition map sends $\mu_1$ to $-\mu_1'$ and $(-1,0)$ to $(-1,0)$. The corresponding matrix  with respect to the bases $(\lambda_1,\mu_1)$ and $(\lambda_1',\mu_1')$ is therefore
  \begin{equation}
    \begin{pmatrix}
      1& 0 \\
      -\lceil \sfrac{q}{p} \rceil -\lceil \sfrac{q'}{p'} \rceil  & -1
    \end{pmatrix}.\label{eq:gluing-matrix}
  \end{equation}
  Now the claim follows from Lemma~\ref{sum=3Plumbing}.

  Taking into account the considerations from Section~\ref{sec:plumbed-3-manifolds} we see that $\lkinfty{X}$ coincides with the lens space $L(\ell,w)$ with
  \[\sfrac{\ell}{w}=[a_r,\ldots,a_1,\lceil \sfrac{q}{p} \rceil+\lceil \sfrac{q'}{p'} \rceil, a_1',\ldots,a_s'].\]
\end{proof}

\begin{remark}
  Although the negative edge sign has no influence on the homeomorphism type of the resulting $3$-manifold, it does have an influence on the orientation of the fibres in the plumbing construction. 
\end{remark}

\begin{construction}
  \label{cnst:flling-surgery}
  Given two arbitrary (smooth) fillings $W^{p,q}$ and $W^{p',q'}$ of $\lkinfty{X^{p,q}}\approx L(p,-q)$ and $\lkinfty{X^{p',q'}}\approx L(p',-q')$, respectively. We modify $\coinfty{X}$ by surgery as follows.
  We remove distinguished neighbourhoods of the two singular points. The boundaries are homeomorphic to $L(p,-q)$ and $L(p',-q')$, respectively. Hence, we may glue in the two chosen fillings along these boundaries.   The resulting manifold we will denote by $W:=W(p,q,p',q')$. 
\end{construction}

\begin{corollary}
  \label{cor:circle-sum-filling}
    We can express $W$ as a boundary circle sum of $W^{p,q}$ and  $W^{p',q'}$, i.e. we have a homeomorphism
  \[W \approx W^{p,q} \ssum W^{p',q'}.\]
with the same gluing data as before, which is encoded by the gluing of the two plumbing graphs in (\ref{eq:lens-space-graphs}) via a new vertex with label $-\lceil \sfrac{q}{p} \rceil-\lceil \sfrac{q'}{p'} \rceil$.
\end{corollary}

    \begin{proof}
      As in the proof of Theorem \ref{thm:circle-sum}, we start by considering the following commutative diagram 
       \begin{equation*}
      	\begin{tikzcd}
      		S^{3} \arrow[r,"\rho_p"] \arrow[d,hookrightarrow,"i"] & \lkinfty{X^{p,q}} \arrow[d,hookrightarrow] \\
      		D^4 \arrow[r,"\theta_p"] \arrow[d,"m_{q}"]& \coinfty{X^{p,q}}\arrow[dl,"\pi_{p,q}"]\\
      		D^2 &
      	\end{tikzcd}.
      \end{equation*}
     Note that the isolated singular point $\nu \in \coinfty{X^{p,q}}$ lies in the interior of $\coinfty{X^{p,q}}$. Hence, we can choose a small distinguished open neighbourhood $U$ of $\nu$ such that $U \approx C(L(p,q))$ and $U \cap \partial \coinfty{X^{p,q}} = \emptyset$. One way to obtain such an open neighbourhood is to choose a small open disk $V$ around $0 \in D^2$. Then the subset $\theta_p(m_q^{-1}(V)) \subset \coinfty{X^{p,q}}$ is the desired distinguished open neighbourhood.

     \noindent
    Now, consider the space $A=W^{p,q} \cup (C(L(p,q)) \setminus U)$. Note that $A \approx W^{p,q}$, since the attached space $C(L(p,q)) \setminus U$ is homeomorphic to a collar neighbourhood of the boundary of $W^{p,q}$. Using the same notation as in the proof of Theorem \ref{thm:circle-sum}, for a point $y \in \partial D^2$, we can choose a small half-tubular neighbourhood $\theta_p(m_q^{-1}(B))$ of the circle $\theta_p(m_q^{-1}(y))$ such that $\theta_p(m_q^{-1}(B)) \subset C(L(p,q)) \setminus U$ and $\theta_p(m_q^{-1}(B)) \cap W^{p,q}=\emptyset$. Similarly, let $C=W^{p',q'} \cup (C(L(p',q')) \setminus U')$. 
    Now, we consider the following push-out diagram
    	\begin{equation}\label{dia:push-out-filling}
    	\begin{tikzcd}
    		\coinfty{\pi^{-1}_{p,q}(L)} \arrow[d,hookrightarrow] \arrow[r,"\approx"] &  	\coinfty{\pi^{-1}_{p',q'}(L)} \arrow[r,hookrightarrow]  & C \arrow[d]  \\
    		A \arrow[rr] & & C \cup A  
    	\end{tikzcd}.
    \end{equation}
    Since $\theta_p(m_q^{-1}(B))$ and $U$ are disjoint, the proof of Theorem \ref{thm:circle-sum} shows that the resulting space $A \cup C$ is a circle sum. Recall that $A \approx W^{p,q}$ and $C \approx W^{p',q'}$. By the universal property of push-outs, it follows that $W \approx W^{p,q} \ssum W^{p',q'} \approx A \cup C \approx W$. The second part of the claim follows from Lemma \ref{lem:isotopic-S1} and Lemma \ref{lem:mu-lambda-basis}, since the circles $\theta_p(m_q^{-1}(y))$ and $\theta_{p^{'}}(m_{q'}^{-1}(y))$ are isotopic to fibres over the spheres corresponding to the left-most vertices of the respective plumbing graphs.  
   \end{proof}
\section{Identifying the contact structure}
\label{sec:identify-contact-struct}
For a lens space $M=L(p,q)$ a corresponding plumbing graph is given by a chain of vertices with
genus $0$ and Euler numbers $-a_1,\ldots,-a_n$, where $\sfrac{p}{q}=[a_1,\ldots,a_n]$ is the Hirzebruch-Jung continued fraction expansion. The group $H_1(M,\ZZ)$ is generated by the fibres of the $S^1$-bundles corresponding to the vertices of the plumbing graph. Then the relations are given by the columns of the \emph{intersection matrix}
 \[Q(M)=Q(\sfrac{p}{q})=Q([a_1,\ldots,a_n])=
\begin{pmatrix}
    -a_1    & 1      & 0      & \cdots & 0      \\
    1      & -a_2    & 1      & \cdots & 0      \\
    0      & 1      & -a_3    & \ddots & \vdots \\
    \vdots & \vdots & \ddots & \ddots & 1      \\
    0      & 0      & \cdots & 1      & -a_r
\end{pmatrix}.
\]
In other words $H_1(M,\ZZ) \cong \coker Q$ (see e.g. \cite[Corollary 5.3.12]{GompfKirbyCalc}). 

To be more precise, using the plumbing construction of 4-manifolds, one can construct a 4-manifold \(W\) such that \(\partial W \cong M\), the intersection form of \(W\) is given by \(Q\), and \(H_{1}(W)=0\). The long exact sequence of the pair \((W,M)\) then takes the form
\begin{align*}
	H_{2}(W)\xrightarrow{i}H_{2}(W,M)\rightarrow H_{1}(M)(\cong \coker(Q))\rightarrow 0,
\end{align*}
where the homeomorphism $i:H_{2}(W)\rightarrow H_{2}(W,M)(\cong \Hom(H_{2}(W)))$ is given by $i(\omega)=Q(\omega,-)$ for every $\omega \in H_{2}(W)$.

\begin{figure}[h]
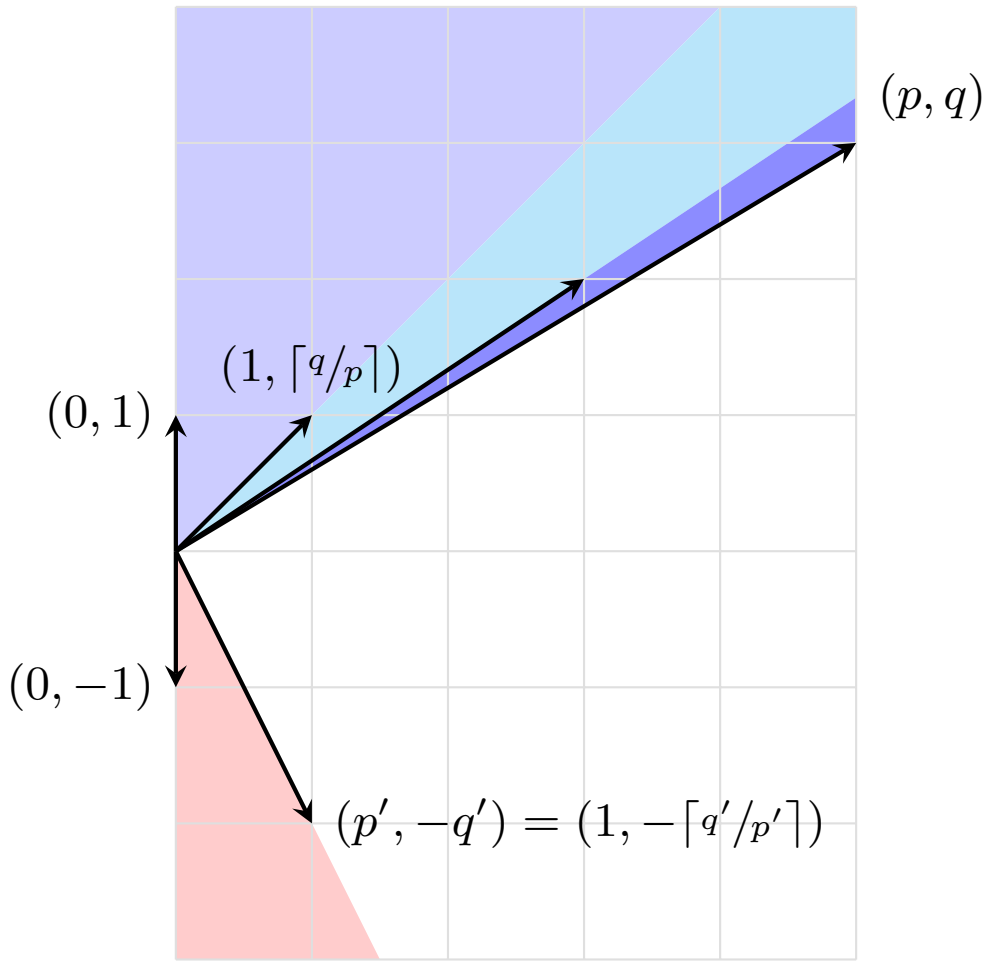

  \centering
  \fantX
  \caption{The resolved fan $\tilde \Sigma$ for $\tilde X'=\tilde X'(5,3;1,2)$}
  \label{fig:fantX1}
\end{figure}

\medskip
Let us recall our description of $X$ via toric constructions. Although $X$ itself was not toric, we could realise it as $\CC^*$-invariant affine open subvariety of some toric $X'$. A (toric) minimal resolution $\tilde X'$ of $X'$ still comes with a toric morphism $\pi \colon \tilde X' \to \PP^1$ and $\tilde X:=\tilde X' \setminus \pi^{-1}(1)$ defines a resolution of $X$. The toric morphism is again given by the projection of the fan $\tilde \Sigma$ (of the resolution) via the map $\ZZ^2 \xrightarrow{(0,1)} \ZZ$ onto the fan of $\PP^1$, see Figure~\ref{fig:fantX1} for an example.
From this we can read off the pullback of the toric prime divisors corresponding to the two rays of the fan of $\PP^1$ (these correspond to the points $0,\infty \in \PP^1$), see e.g. \cite[Prop.~2.1.20]{zbMATH05934474}. We  obtain
\begin{align}
\pi^*\{0\}&=D_0+\alpha_1 E_1  + \ldots +  \alpha_r E_r +qD_{r+1}\label{eq:pullback-0}\\
\pi^*\{\infty\}&=D'_0+\alpha'_1 E'_1  + \ldots +  \alpha'_s E'_s +q'D'_{s+1}\label{eq:pullback-infty}
\end{align}
with $\alpha_i$ and $-\alpha_i'$ being simply the second coordinate of the corresponding ray generator. In particular, we have $\alpha_1=\lceil \sfrac{q}{p} \rceil$ and $\alpha_1'=\lceil \sfrac{q}{p} \rceil$. On the other hand, on $X$ the pullbacks of $0$ and $\infty$ are linearly equivalent to $0$:
\begin{equation}
\pi^*\{0\} \sim \pi^*\{\infty\} \sim 0, \label{eq:relations-trivial-pullback}
\end{equation}
since $\CC$ has trivial Picard group.
The usual choice of an anticanonical divisor in toric geometry would simply the sum over all torus invariant divisors, i.e.
\[
  D_0 + \sum_i E_i +D_r + D_0' + \sum_j E_j' + D_s'.
\]
We could take the restriction to $\tilde X$ as an anticanonical divisor on $\tilde X$. Using the relations (\ref{eq:relations-trivial-pullback}) we may choose a linearly equivalent one  
\begin{equation}
  K_{\tilde X}=\sum_{i} (1-\alpha_i)E_i +(1-q)D_r  + \sum_{j} (1-\alpha_j')E_j' + (1-q')D_s',
  \label{eq:-KX}
\end{equation}
which is not supported in $D_0$ and $D_0'$.

Let us write $W$ for the preimage of  $\coinfty{X}$ under the resolution and $M$ for its boundary, which gets identified with $\lkinfty{X}$.
Then $-i([K_X]) \in H_2(W,M) \cong H^2(W)$ coincides with $c_1(J)$. On the other hand, we also have the induced resolutions of $X^{p,q}\cong X_\sigma$ and
$X^{p',q'}\cong X_{\sigma'}$ (which are open affine subvarieties of $X'$). Let us denote the corresponding resolutions of $\coinfty{X^{p,q}}$ and $\coinfty{X^{p',q'}}$ by  $W^{p,q}$ and $W^{p',q'}$, respectively. Remember from Section~\ref{sec:links-cycl-quot} that $W^{p,q}$ and $W^{p',q'}$ are plumbed $4$-manifolds corresponding to the graphs in (\ref{eq:lens-space-graphs}) and the exceptional curves of the resolutions are identified with the $0$-section of the disc bundles in the plumbing construction.

The gluing construction in Section~\ref{sec:lens-spaces-as-inftylinks} takes place away from the singular points (which lie outside $\pi^{-1}(L)$ in the notation there). Hence, $W$ is similarly obtained by the same boundary circle sum operation from $W^{p,q}$ and $W^{p',q'}$. Hence, $W$ is the plumbed $4$-manifold corresponding to the graph in (\ref{eq:plumbing-infty-link}). The intersection form on $W$ is then given by the one corresponding to the plumbing graph. Here, the classes of $E_r\ldots,E_1$ in $H_2(W)$ are identified with the basis elements  $e_1,\ldots,e_r$ corresponding to the vertices  on the left and the classes of $E_1',\ldots, E_s'$ correspond to basis elements $e_{r+2},\ldots,e_{r+s+1}$ on the right (with the central vertex being left out).
\begin{theorem}
  \label{thm:contact-structure-lkinfty}
  The contact structure on $\lkinfty{X}$ corresponds to the rotation vector
  \[
    r^+=(2-a_r,\ldots,2-a_1,\lceil \sfrac{q'}{p'} \rceil-\lceil \sfrac{q}{p} \rceil ,a_1'-2,\ldots,a_s'-2).
  \]
\end{theorem}
\begin{proof}
  To express $c_1(J)=i([-K_X]) \in H^2(W)\cong \Hom(H_2(W),\ZZ)$ in the dual basis $e^*_1,\ldots,e^*_{r+s+1}$ corresponding to the vertices of (\ref{eq:plumbing-infty-link}) we need to calculate the intersection numbers
  $Q([-K_X],e_i)=\langle i([-K_X]), e_i \rangle$. The resulting intersection numbers are the entries of the vector
  \[
    r=(2-a_r,\ldots,2-a_1,\lceil \sfrac{q'}{p'} \rceil-\lceil \sfrac{q}{p} \rceil ,2-a_1,\ldots,2-a_s).
  \]
 Recall from Section~\ref{sec:cont-struct-lens} that Honda's rotation vectors are coordinate vectors of the first Chern class of a Stein structure on the plumbed $4$-manifold $W^+$ obtained from the standard plumbing graph of the lens space $\lkinfty{X}$. Here, the chosen basis $e_1^+,\ldots,e_{r+s+1}^+$ is the one arising from this plumbing. The standard plumbing graph coincides with the one in (\ref{eq:plumbing-infty-link}) up to the negative edge. Hence, it follows from the considerations in Section~\ref{sec:plumbed-3-manifolds} that we have a homeomorphism $\varphi \colon W \to W^+$, with
  $\varphi_*(e_i)=e_i^+$ for $1\leq i \leq r+1$ and $\varphi_*(e_i)=-e_i^+$ for $r+2\leq i \leq r+s+1$. In our chosen coordinates this means $\varphi_*(r)=r^+$. Hence, the induced contact structure on $\lkinfty{X}$ is given by $\xi_{r^+}$.
\end{proof}

\begin{lemma}
  \label{lem:p-q-p1-q1-for-r}
  Consider a complexity-$1$ rotation vector $r$ for a lens space $L(\ell,m)$ with continued fraction expansion $\sfrac{\ell}{m}=[b_1,\ldots,b_n]$. For every break-and-flip operation $\operatorname{bf_i^\pm}$ which transforms $r$ into a standard rotation vector there are pairs $p,q$ and $p',q'$ of coprime integers with the following properties
  \begin{align*}
    \modfrac{p}{-q} &= [b_{i-1},\ldots,b_{1}],\\
    \modfrac{p'}{-q'} &= [b_{i+1},\ldots,b_{n}],\\
    b_i&=\lceil \sfrac{q}{p} \rceil+\lceil \sfrac{q'}{p'} \rceil,\\
    r_i&=\lceil \sfrac{q'}{p'} \rceil-\lceil \sfrac{q}{p} \rceil.
  \end{align*}
\end{lemma}
\begin{proof}
  W.l.o.g. the rotation vector has the form
  \[r=(2-b_1,\ldots,2-b_{i-1},r_i,b_{i+1}-2,\ldots,b_n-2).\]
   We set $b=\sfrac{(b_{i}-r_i)}{2}$ and $b' = \sfrac{(b_i+r_i)}{2}$ and consider
  \begin{align*}
    \frac{q}{p}:=b-\frac{1}{[b_{i-1},\ldots,b_1]}\;\;,\;\:
    \frac{q'}{p'}:=b'-\frac{1}{[b_{i+1},\ldots,b_n]}.
  \end{align*}
We show that $p,q,p',q'$ have the desired properties. Note that if $\sfrac{l}{m}=[b_{1},\cdots,b_{n}]$, then $\sfrac{m}{l}=[0,-b_{1},\cdots,-b_{n}]$ and $-\sfrac{l}{m}=[-b_{1},\cdots,-b_{n}]$. It follows that $\lceil \sfrac{q}{p} \rceil=\lceil b+[0,b_{i-1},\cdots,b_{1} ]\rceil=\lceil b \rceil$. Since $2-b_i \leq r_i \leq b_i-2$ and $(b_i-r_i) \in 2\mathbb{Z}$, we have $\lceil \sfrac{q}{p}\rceil + \lceil\sfrac{q'}{p'}\rceil=b_{i}$ and $\lceil\sfrac{q'}{p'}\rceil-\lceil \sfrac{q}{p}\rceil  =r_{i}$.

Furthermore, we have $\frac{-q}{p}=-b+[0,b_{i-1},\cdots,b_{1}]$. Hence, we obtain $ \frac{(-q \;\mathbf{mod}\;p)}{p}=[0,b_{i-1},\cdots,b_{1}]$, which yields $ \modfrac{p}{-q}= [b_{i-1},\ldots,b_{1}]$.
\end{proof}

\begin{corollary}
  \label{cor:realising-cplx-1-structures}
  Every complexity-$1$ tight contact structure on a lens space appears as $\lkinfty{X}$ with $X=X(p,q,p',q')$ as in the construction from Section~\ref{sec:lens-spaces-as-inftylinks}.
\end{corollary}
\begin{proof}
  Consider a complexity-$1$ rotation vector on the lens space $L(\ell,m)$. We consider $X=X(p,q;p',q')$ with $p,q,p',q'$ chosen according to Lemma~\ref{lem:p-q-p1-q1-for-r}. By Corollary~\ref{cor:boundary-plumbing} we have  $\lkinfty{X}=L(\ell,m)$ and by Theorem~\ref{thm:contact-structure-lkinfty} the induced contact structure on $\lkinfty{X}$ is $\xi_r$.
\end{proof}

\begin{corollary}
  \label{cor:S1-invariance-of-cplx-1}
Every complexity-1 contact structure on a lens space is isotopic to one that is invariant under an $S^1$-action.
\end{corollary}
\begin{proof}
  This follows immediately from the $S^1$-equivariant construction of $\lkinfty{X}$.
\end{proof}

\begin{corollary}
  \label{cor:realising-cplx-1-fillings}
  Every minimal symplectic filling of a complexity-$1$  tight contact structure on a lens space appears as $W=W(p,q,p',q')$ from Construction~\ref{cnst:flling-surgery}. Here, we may assume that the fillings $W^{p,q}$ and $W^{p',q'}$ are Milnor fibres of the cyclic quotient singularities $\sfrac{1}{p}(1,-q)$ and $\sfrac{1}{p'}(1,-q')$, respectively. 
\end{corollary}
\begin{proof}
Consider a lens space $L(\ell,m)$ corresponding to the continued fraction $\sfrac{\ell}{m}=[b_1,\ldots,b_n]$.
Given a complexity-$1$ rotation vector $r$ and a break-and-flip operation, which transforms $r$ into a standard rotation vector. We consider $p,q,p',q'$ as provided by Lemma~\ref{lem:p-q-p1-q1-for-r}. Then
$L(p,-q)=\lkinfty{X^{p,q}}$ and $L(p',-q')=\lkinfty{X^{p',q'}}$ are the pieces of the break-and-flip operation.
For every pair of minimal symplectic fillings $W^{p,q}$ and $W^{p',q'}$ Construction~\ref{cnst:flling-surgery} yields a filling $W \cong W^{p,q} \ssum W^{p',q'}$ by Corollary~\ref{cor:circle-sum-filling}. On the other hand, by Theorem~\ref{cor:etnyre-roy-cplx-1} every minimal symplectic filling of $\xi_r$ arises in this way.
\end{proof}

\section{Deformations}
\label{sec:deformations}
We have realised complexity-$1$ contact structures on lens spaces as links at infinity  of affine open subsets of  non-affine toric varieties. However, the situation is still unsatisfactory for at least two reasons.
\begin{inparaenum}
\item Our goal is to realise lens spaces as boundaries of Milnor fibres and not as links at infinity and \label{item:problem1}
\item our construction provides a symplectic filling of the contact structure only in the case when the original toric variety was already smooth, but the only lens space which arises in this way are those of the form $L(m,1)$. \label{item:problem2}
\end{inparaenum}
We will fix these issues by $\CC^*$-equivariantly degenerating $X$ to a non-normal toric variety $Z$ and smoothing $X$ in two separate steps. The equivariant structure of the degeneration will allow us to combine both families into a smoothing of $Z$ and to identify the compact core of the smooth fibre with the Milnor fibre of $Z$.

\begin{definition}[Cone singularity]
  By a cone singularity we mean an affine variety on which $\CC^*$ acts with positive weights.
  The \emph{vertex} of the cone singularity is the unique fixed point of the action.
\end{definition}

\begin{definition}[Deformation]
  A \emph{deformation} of a variety $X$ over $(S,o)$ is a flat morphism $f \colon \X \to S$ onto an irreducible base $S$, such that the scheme-theoretic fibre over $o$ is isomorphic to $X$.

  A deformation is called \emph{special} if we have $S=\CC$ and $\X$ admits a $\CC^*$-action, such that $f\colon \X \to \CC$ becomes  $\CC^*$-equivariant with respect to the standard $\CC^*$-action on $\CC$, given by multiplication.

  We also call $\X \to \CC$ a \emph{special degeneration} of the generic fibre $\X_1$ to the special fibre $\X_0$.
  
  A \emph{special deformation of a cone singularity} is a special deformation of affine varieties, such that $\CC^*$-acts with positive weight.
\end{definition}

Note that for a special deformation all fibres outside $0$ are isomorphic via the $\CC^*$-action.

\begin{definition}[Milnor fibre]
  \label{def:milnor-fibre}
  Given a point $x$ on some affine variety $X$.   Fix a deformation $\X \to (S,o)$ of $X$ over an irreducible base $S$ with special fibre $\X_o$ being isomorphic to $X$. We make the following choices
  \begin{itemize}
  \item an embedding $\X \subset \CC^N \times S$
  \item a proper real analytic function $\rho \colon \CC^N \to \RR_{\geq 0}$, such that $\rho^{-1}(0)={x}$,
  \item an $\epsilon > 0$ sufficiently small such for $\delta \in (0,\epsilon]$ the intersection $\X_o \cap \rho^{-1}([0,\delta]) \subset \CC^N$ is a cone over its boundary. 
  \end{itemize}
  Then for generic $s \in S$ sufficiently close to $o$, the topological type of $\rho^{-1}([0,\epsilon]) \cap \X_s$ is independent of the choices made and is called the \emph{Milnor fibre} of $x \in X$ with respect to the deformation $\X \to (S,o)$.
\end{definition}

\begin{remark}
  If the nearby fibre in the deformation has isolated singularities and $\rho$ is strictly plurisubharmonic, then the boundary of the Milnor fibre is smooth and it carries a contact structure, which again is independent of the choices made. Similarly if the nearby fibre is smooth, then the Milnor fibre comes with the well-defined Liouville structure.

  In fact, even if $\rho$ is merely plurisubharmonic we obtain a uniquely determined contact structure or Liouville structure, respectively, as follows. Replace $\rho$ by a small strictly plurisubharmonic perturbation. Then the corresponding boundaries or sublevel sets are diffeomorphic and by Gray's Stability Theorem or Moser's Lemma, respectively, the induced contact structure or Liouville structure does not depend on the choice of the perturbation.
\end{remark}

\begin{lemma}
  \label{lem:compact-core=milnor-fibre}
  Consider  an $\CC^*$-equivariant embedded deformation $\Z \subset \CC^N \times S \to S$, where $\CC^*$-acts with positive weights on $\CC^N$ and with a fixed point $o \in S$.
  Assume we have a $z \in \Z_s$ for some $s \in S$, with $\lim_{t \to 0} t.z = z_o \in \Z_o$.  Then for $s' \in S$ sufficiently close to $s$, the  Milnor fibre of $(\Z_o,z_o)$ is homeomorphic to the compact core of $\Z_{s'}$.

  If $\Z_{s'}$  has only isolated singularities, then the link at infinity is contactomorphic to the boundary of the Milnor fibre. If $\Z_{s'}$ is smooth, then the Milnor fibre of $Z$ is  Liouville isomorphic to the compact core.
\end{lemma}
\begin{proof}
  Assume $\CC^*$ acts with weights $u_1,\ldots,u_N$. Then the vertex of $Z$ lies in the origin of $\CC^N$. Pick positive integers $\alpha_1, \ldots, \alpha_N$, such that $\alpha:=\alpha_1u_1=\ldots=\alpha_Nu_N$, set $\rho(x)=\sum_{i=1}^N |x_i|^{2\alpha_i}$ and fix $\epsilon$  and $\delta  > 0$ with $0 < \delta \ll \epsilon$, such that $\Z_{t} \cap \rho^{-1}([0,\epsilon])$ realises the Milnor fibre for $0 < \dist(t,o) \leq \delta$. Now, fix $R > 0$, such that $\Z_{s} \cap \rho^{-1}([0,R])$ realises the compact core of $\Z_s$. Then $\Z_{s'} \cap \rho^{-1}([0,R])$  will also realise the compact core of $\Z_{s'}$ for $s'$ sufficiently close to $s$. Now, we set $\lambda:= \sqrt[2\alpha]{\sfrac{\epsilon}{R}} \in \RR_{\geq 0} \subset \CC^*$. Then we have
  \[\lambda.(\Z_{s'} \cap \rho^{-1}([0,R])) =  \Z_{\lambda s'} \cap \rho^{-1}([0,\epsilon]).\]
  The left-hand-side is the image of the compact core under the action of an element of $\CC^*$. For $R$ sufficiently large we will have $\dist(\lambda.s,0) < \delta$. Due to continuity of the action, for $s'$ sufficiently close to $s$ we then also have $\dist(\lambda s',o)<\delta$. Hence, the right-hand side is homeomorphic (or even diffeomorphic if smooth) to the Milnor fibre.

  For the statement concerning contact and symplectic structure we need to refine the argument from above. Notice that $\rho$ is plurisubharmonic. Hence, we may perturb it to obtain a strictly plurisubharmonic function. Then the diffeomorphism type does not change under the small perturbation and a the contact structure or Liouville structure does not depend on the choice of the perturbation by Gray's Stability Theorem or Moser's Lemma, respectively. Take e.g.
  \[
    \rho_{\lambda}(x)= \rho(x)+ \gamma \cdot \sum_i\lambda^{2(\alpha-u_i)}|x_i|^2
  \]
  for $0 < \gamma \ll \delta$. Then we obtain
  \[\lambda.(\Z_{s'} \cap \rho^{-1}_{1}(R)) =  \Z_{\lambda s'} \cap \rho^{-1}_{\lambda}(\epsilon).\]
  Both $\rho_{1}$ and $\rho_{\lambda}$ are small perturbation of $\rho$. Hence, the automorphism induced by $\lambda$ maps the link at infinity of $\Z_{s'}$ holomorphically onto the boundary of the Milnor fibre of $(\Z_{o},z_o)$. Similarly, the compact core is mapped holomorphically onto the Milnor fibre.  
\end{proof}

\begin{proposition}
\label{prop:X-as-special-deformation}
For $p,p'>1$ the affine variety $X=X(p,q;p',q')$ from Section~\ref{sec:lens-spaces-as-inftylinks} is isomorphic to the generic fibre $\Z_1$ of a special deformation $\Z \to \CC$ of a non-normal complex toric surface singularity $Z$.

Moreover, there is a $\CC^*$-equivariant embedding $\Z \subset \CC^N \times \CC$, such
that the compactification $\hat \Z := \bar \Z \subset \PP^N \times \CC$
has a normal toric surface $\hat X \cong \hat \Z_1$ as its generic fibre.
\end{proposition}
\begin{proof}
  It follows from the construction that $X$ is an affine complex surface with an effective $\CC^*$-actions.  From the construction it is not hard to see, that the only invertible functions on $X$ are the constants.  Then it follows from \cite[Cor.~3.11]{seminormal} that $X$ admits a special degeneration to a not-necessarily normal toric variety.

  On the other hand, if the special fibre were normal then the boundary of the Milnor fibre would be contactomorphic to the link of that singularity. Since lens spaces are obtained from linear plumbing with genus-$0$  bases, the resolution graph of that singularity would have the same form. Hence, the singularity has to be a cyclic quotient singularity. But then the induced contact structure would be the standard one, which is not the case, since by Corollary~\ref{cor:realising-cplx-1-structures} the contact structure on $\lkinfty{X}$ is not the standard one and by Lemma~\ref{lem:compact-core=milnor-fibre} the link a infinity $\lkinfty{X}$ is contactomorphic to the boundary of the Milnor fibre.

  For the second statement consider $\hat X$ given by the completion $\hat \Sigma$ of the fan $\Sigma$ with additional ray generators $(-1,0)$ and $(1,0)$. This fan comes again with a map to the fan of $\PP^1$ via the projection to the first coordinate. Let denote the corresponding morphism $\hat X \to \PP^1$ again by $\pi$. Then we have \[X \cong \hat X \setminus (D_{(-1,0)} \cup D_{(1,0)} \cup \pi^{-1}(1)).\]
  Here, $D_{(-1,0)}$ and $D_{(1,0)}$ denote the toric prime divisors corresponding to the additional rays. Since $\{0\} \sim \{1\}$ holds on $\PP^1$, by \cite[Prop.~2.1.20]{zbMATH05934474}  we then have $\pi^{*}\{1\} \sim \pi^*\{0\}=\D_{(0,1)} + qD_{(p,q)}$.  Using the standard ampleness criterion for toric divisors one sees that \[D:=a\cdot \pi^*\{1\} + b \cdot D_{(1,0)}\] is ample for $a$ and $b$ sufficiently large.

  Corollary~3.11 in \cite{seminormal} actually provides a special degeneration $\Z \to \CC$, such that the total space admits a non-trivial fibrewise $\CC^*$-action.
  If the special fibre is integral then the special fibre is a $\CC^*$-invariant prime divisor, which induces a $\CC^*$-invariant divisorial valuation $\nu$ on $\CC[\Z]$. Via the trivialisation $\Z|_{\CC^*} \cong X \times \CC^*$ this induces a $\CC^*$-invariant valuation on $\CC[X]$. We recover $\Z$ via the Rees construction from the filtration $F_\nu^k$ of $\CC[X]$ given by $\nu$.

  Consider the section ring
  \[R=R(D)=\bigoplus_m H^0(\hat X, \CO(mD))z^m.\]
  Since $D$ was $\CC^*$-invariant, we have even a $\ZZ^2$-grading on $R$ and a $(\CC^*)^2$-action on $\spec R$. This is a complexity-$1$ torus action.  We may extend $\nu$ to a valuation on $R$ via  $\tilde \nu(\sum_m f_m) := \min \{\nu(f_m) \mid f_m \neq 0\}$. Then $\tilde \nu$ is a $(\CC^*)^2$-invariant valuation.  It follows from \cite[Thm.~5.4]{zbMATH07323066} that the associated graded ring $\operatorname{gr} R$ is finitely generated. Moreover,  lifts of the generators of  $\operatorname{gr} R$ together with $t$ then generate the Rees algebra
  \(\mathcal{R}_{\tilde \nu} = \bigoplus_k F_{\tilde \nu}^k R \cdot t^{-k}.\)
  Then  $\hat \Z:=\proj_{\A^1}(\mathcal{R}_{\tilde \nu})$ defines a $\CC^*$-equivariant compactification of $\Z$ and we have $\Z = \hat \Z \setminus V(z)$. We may then choose $m \gg 0$, such that  $\CO(m)$ defines the desired embedding $\hat \Z \subset \PP^N \times \CC$.
\end{proof}

\begin{corollary}
  \label{cor:realising-cplx-1-structs}
  Every complexity-$1$ contact structure on a lens space is obtained as the boundary of a Milnor fibre of a non-normal complex toric surface singularity.
\end{corollary}
\begin{proof}
  Proposition~\ref{prop:X-as-special-deformation} together with Lemma~\ref{lem:compact-core=milnor-fibre} implies that the link at infinity of $X(p,q;p',q')$ is the boundary of a Milnor fibre of a non-normal complex toric surface singularity. Now the claim follows by Corollary~\ref{cor:realising-cplx-1-structures}.
\end{proof}

Our aim for the remainder of this section is to prove the following refinement, which also covers the fillings of these contact structures.
\begin{theorem}
  \label{thm:Milnor-fibres}
  Up to diffeomorphism every minimal symplectic filling  of a complexity-$1$ contact structure on a lens space can be realised as a Milnor fibre of a non-normal complex toric surface singularity.
\end{theorem}

This can be seen as a generalisation of the following result, which follows directly
from Lisca's classification \cite[Thm.~1.1]{zbMATH05216373} and \cite[Thm. 10.1.11]{zbMATH05788162}.
\begin{theorem}
  \label{thm:standard-fillings}
  Every minimal symplectic filling of the standard contact structure on the lens space $L(p,q)$ is diffeomorphic to the Milnor fibre of the cyclic quotient singularity $\sfrac{1}{p}(1,q)$.
\end{theorem}

We consider a toric compactification $\hat X \subset \PP^N$ of $X$. 
\begin{lemma}
  \label{lem:combined-smoothings-projective}
  Fix smoothings of the two cyclic quotient singularities $\sfrac{1}{p}(1,-q)$ and $\sfrac{1}{p'}(1,-q')$.  
  \begin{enumerate}
  \item  Then there exists a deformation $\hat \X \to S$  of $\hat X$ over some irreducible base $(S,o)$, such that  $\hat X$ induces analytically locally the chosen smoothings on the singularities of the open subset $X \subset \hat X$.
  \item If we are additionally given an ample line bundle $L$ on $\hat X$, then there exists a relatively ample line bundle $\L$ on $\hat X$ with $\L|{\X_o}=L$.\label{item:line-bundle-extension}
  \end{enumerate}
\end{lemma}
\begin{proof}
  Assume that $\hat X$ is given by the fan $\hat \Sigma$.   Using the generalised Euler sequence for toric varieties we obtain
  \[
    H^2(\hat X, \CT_{\hat X}) \cong \bigoplus_{\rho \in \hat \Sigma^{(1)}} H^2(\hat X, \CO(D_\rho))
  \]
  see e.g. \cite[Lemma 2.5]{zbMATH07224494}. On the other hand, by Toric Serre Duality \cite[Theorem 9.2.10]{zbMATH05934474}, we have \[H^2(\hat X, \CO(D_\tau))=H^0(\hat X, \CO(K_{\hat X} - D_\tau)).\]
  The divisor $-K_{\hat X} +D_{\tau}=D_\tau + \sum_\rho D_\rho$ is effective. Hence $H^0(\hat X, \CO(K_{\hat X} - D_\tau))$ and, therefore, $H^2(\hat X, \CO(D_\tau))$ vanishes for every $\tau \in \hat \Sigma^{(1)}$. Consequently also
  $H^2(\hat X, \CT_{\hat X})$ vanishes. Via the same kind of argument or by Demazure vanishing we also see $H^2(\CO_{\hat X})=0$.  Now it follows e.g. by the proofs of \cite[Thm~2.6,2.7]{zbMATH07632932} that there exist a deformation $\hat X \to S$ which induces the local smoothings. Indeed, the proof of  \cite[Thm.~2.7]{zbMATH07632932} shows that there is a formal deformation of $\hat X$ which on the affine charts coincides with the formal deformations induced by the local smoothings. The proof of \cite[Thm~2.6]{zbMATH07632932} shows that there is an algebraic family which induces the formal deformation.

  The vanishing of $H^2(\CO_{\hat X})$ allows us also to extend the line bundle $L$ in the neighbourhood of the special fibre to a relatively ample line bundle.
\end{proof}

\begin{proposition}
  \label{prop:hilb}
  Consider a $\CC^*$-equivariantly embedded  special degeneration $\Z \subset \CC^N \times \CC$ of $X$ and its compactification $\hat \Z \subset \PP^N \times \CC$.
  We set $\hat Z = \hat \Z_0$ and $\hat X=\hat \Z_1$. For every embedded deformation $\hat \X \subset \PP^N \times S$  of $\hat X$ there is an irreducible component $S'$ of the Hilbert scheme
  $\Hilb_{\hat Z}(\PP^N)$, containing $[\hat Z]$, such that $\X \to S$ is induced by a morphism $\varphi \colon S \to S'$.
\end{proposition}
\begin{proof}

  The special fibre $\hat X$ and the general fibre $\hat \X_s$ correspond to points in the Hilbert scheme  $\Hilb_{\hat Z}(\PP^N)$. It remains to show that there exists a component of the Hilbert scheme containing both $[\hat Z]$ and $[\hat \X_s]$.
  The $\CC^*$-action on $\hat Z$, which corresponds to the special deformation induces a $\CC^*$-action on the Hilbert scheme fixing the point $[\hat Z]$. The components of the Hilbert scheme are closed and $\CC^*$-invariant.
  The point $[\hat X]$ lies on a compoment that also contains $[\hat \X_s]$. By $\CC^*$-invariance the whole orbit
  $\CC^*.[\hat X]$ lies in this component. On the other hand, we have $[\hat Z] \in \overline{\CC^*.[\hat X]}$. Hence, also $[\hat Z]$ lies in that component.
\end{proof}

\begin{theorem}
  \label{thm:combined-smoothing-affine}
  For fixed smoothings of the cyclic quotient singularities $\sfrac{1}{p}(1,-q)$ and $\sfrac{1}{p'}(1,-q')$  there exists a smoothing of $\X \to (S,o)$ of $X=X(p,q;p',q')$, which induces
  the considered local smoothings of the singularities. Moreover, the compact core of the nearby fibre $\X_{s'}$ is Liouville isomorphic to  a Milnor fibre of a non-normal complex toric surface singularity.
\end{theorem}
\begin{proof}
  We consider the special degeneration $\Z \subset \CC^N \times \CC$ of $X$ and its compactification $\hat \Z \subset \PP^N \times \CC$ from Proposition~\ref{prop:X-as-special-deformation}.
  We also fix the corresponding affine chart $\CC^N \subset \PP^N$. Now,  we apply  Lemma~\ref{lem:combined-smoothings-projective} to the
 compactification $\hat X  \cong \Z_1 \subset \PP^N$, take $L=\CO(1)|_{\hat X}$ and apply part~(\ref{item:line-bundle-extension}) from Lemma~\ref{lem:combined-smoothings-projective} to extend $L$ to a relatively ample  line bundle $\L$ on $\hat \X$. After passing to an appropriate power and to the corresponding Veronese reembedding of $\hat \Z$, we may assume that $\L$ defines an embedding $\hat \X \subset \PP^N \times S$. Restriction to the affine chart  $\CC^N\subset \PP^N$ gives us the desired family $\X$.

  Now, we set $S'$ to be the component of $\Hilb_{\hat Z}(\PP^N)$ from Proposition~\ref{prop:hilb}.  We take $\hat \Z \to S'$  to be the deformation induced by the universal family over  $\Hilb_{\hat Z}(\PP^N)$. Restricting $\hat \Z$ to our affine chart $\CC^N \subset \PP^N$ leads to a family $\Z \to S'$  as in Lemma~\ref{lem:compact-core=milnor-fibre}. It follows that the compact core of $X_{s'}$ is indeed Liouville isomorphic to a Milnor fibre of the non-normal toric singularity $Z=\Z_o$.
\end{proof}

\begin{proof}[Proof of Theorem~\ref{thm:Milnor-fibres}]
  By Corollary~\ref{cor:realising-cplx-1-fillings} every minimal symplectic filling
  is of the form $W=W(p,q;p',q')$ from Construction~\ref{cnst:flling-surgery} and we may assume that the
  fillings $W^{p,q}$ and $W^{p',q'}$, which go into this constructions are Milnor fibres of $\sfrac{1}{p}(1,-q)$ and $\sfrac{1}{p'}(1,-q')$, respectively. We consider the corresponding smoothings and obtain a smoothing of $X$ via Theorem~\ref{thm:combined-smoothing-affine}.  Then we may use the Ehresmann Fibration Theorem to conclude that the compact core of a nearby fibre is diffeomorphic to $W$. Now, the last claim of Theorem~\ref{thm:combined-smoothing-affine} shows that $W$ is also diffeomorphic to a Milnor fibre of a non-normal complex toric surface singularity.
\end{proof}

\begin{example}
  Consider the choices $p=p'=1$ and $q'=q=k$. Then $X=X(p,q;p',q')=X(1,k;1,k)$ is already smooth. We obtain $\lkinfty{X}\approx L(2k,1)$ by Corollary~\ref{cor:boundary-plumbing}. By Theorem~\ref{thm:contact-structure-lkinfty} it comes with the contact structure $\xi_{(0)}$ corresponding to the rotation vector $(0)$. Studying the situation in detail shows that the special degeneration to a non-normal toric singularity is given by the equation $xy^k+z^2+t$ with $t$ being the parameter of the deformation.

  This is precisely the example studied in \cite{zbMATH05183764}. Note, that on a lens space $L(m,1)$ the only contact structure with trivial Chern class is given by the rotation vector $r=(0)$. Hence, the other contact structures cannot be realised as boundaries of Milnor fibres of complete intersection singularities. However, our construction leads to fillings by Milnor fibres for contact structures in this case (also for odd $m$) by choosing $p=p'=1$ and $q,q'$ appropriately such that $q+q'=m$. 
\end{example}

\begin{example}
  One can show using Corollary~\ref{cor:boundary-plumbing} that for $q=q'=\ell$ and $p=w$, $p'=d\ell-w$, the link at infinity of $X=X(p,q;p',q')$ is of the form $L(d\ell^2,dw\ell-1)$. Those are precisely the links of so-called $T$-singularities. The corresponding special deformations are studied in \cite{seminormal} in more detail. By the results there, those are precisely the cases where we obtain our fillings as Milnor fibres of \emph{seminormal} toric singularities.

  However, not all complexity-$1$ contact structures on $L(d\ell^2,dw\ell-1)$ can be realised by these choice for $p,q,p',q'$. Our more general constuction here provides also the remaining ones, but as boundaries of Milnor fibres of surface singularities which are not longer seminormal.
\end{example}

\label{sec:poldivs}
\printbibliography

@article{zbMATH03721658,
 author = {Varchenko, A. N.},
 title = {Contact structures and isolated singularities},
 fjournal = {Moscow University Mathematics Bulletin},
 journal = {Mosc. Univ. Math. Bull.},
 issn = {0027-1322},
 volume = {35},
 number = {2},
 pages = {18--22},
 year = {1980},
 language = {English},
 zbMATH = {3721658},
 Zbl = {0461.53022}
}

@incollection{zbMATH05504309,
 author = {Seidel, Paul},
 title = {A biased view of symplectic cohomology},
 booktitle = {Current developments in mathematics, 2006},
 isbn = {978-1-57146-167-4},
 pages = {211--253},
 year = {2008},
 publisher = {Somerville, MA: International Press},
 language = {English},
 zbMATH = {5504309},
 Zbl = {1165.57020}
}

@article{zbMATH01965484,
 author = {Caubel, Cl{\'e}ment and Tib{\u{a}}r, Mihai},
 title = {The contact boundary of a complex polynomial},
 fjournal = {Manuscripta Mathematica},
 journal = {Manuscr. Math.},
 issn = {0025-2611},
 volume = {111},
 number = {2},
 pages = {211--219},
 year = {2003},
 language = {English},
 doi = {10.1007/s00229-003-0366-4},
 zbMATH = {1965484},
 Zbl = {1032.32017}
}

@article{zbMATH01054508,
 author = {Lisca, P. and Mati{\'c}, G.},
 title = {Tight contact structures and {Seiberg}-{Witten} invariants},
 fjournal = {Inventiones Mathematicae},
 journal = {Invent. Math.},
 issn = {0020-9910},
 volume = {129},
 number = {3},
 pages = {509--525},
 year = {1997},
 language = {English},
 doi = {10.1007/s002220050171},
 zbMATH = {1054508},
 Zbl = {0882.57008}
}

@article{zbMATH08154511,
 author = {Marinkovi{\'c}, Aleksandra and Starkston, Laura},
 title = {On contact 3-manifolds that admit a nonfree toric action},
 fjournal = {Bulletin of the London Mathematical Society},
 journal = {Bull. Lond. Math. Soc.},
 issn = {0024-6093},
 volume = {58},
 number = {1},
 pages = {22},
 note = {Id/No e70259},
 year = {2026},
 language = {English},
 doi = {10.1112/blms.70259},
 zbMATH = {8154511}
}

@book{zbMATH00447302,
 author = {Fulton, William},
 title = {Introduction to toric varieties. {The} 1989 {William} {H}. {Roever} lectures in geometry},
 fseries = {Annals of Mathematics Studies},
 series = {Ann. Math. Stud.},
 volume = {131},
 isbn = {0-691-00049-2},
 year = {1993},
 publisher = {Princeton, NJ: Princeton University Press},
 language = {English},
 doi = {10.1515/9781400882526},
 zbMATH = {447302},
 Zbl = {0813.14039}
}

@incollection{zbMATH07632932,
 author = {Petracci, Andrea},
 title = {On deformations of toric {Fano} varieties},
 booktitle = {Interactions with lattice polytopes. Selected papers based on the presentations at the workshop, Magdeburg, Germany, September 14--16, 2017},
 isbn = {978-3-030-98326-0; 978-3-030-98327-7},
 pages = {287--314},
 year = {2022},
 publisher = {Cham: Springer},
 language = {English},
 doi = {10.1007/978-3-030-98327-7_14},
 zbMATH = {7632932},
 Zbl = {1502.14095}
}

@article{zbMATH03870229,
 author = {Neumann, Walter D.},
 title = {A calculus for plumbing applied to the topology of complex surface singularities and degenerating complex curves},
 fjournal = {Transactions of the American Mathematical Society},
 journal = {Trans. Am. Math. Soc.},
 issn = {0002-9947},
 volume = {268},
 pages = {299--343},
 year = {1981},
 language = {English},
 doi = {10.2307/1999331},
 zbMATH = {3870229},
 Zbl = {0546.57002}
}

@article{zbMATH01533579,
 author = {Neumann, Walter D. and Norbury, Paul},
 title = {Unfolding polynomial maps at infinity},
 fjournal = {Mathematische Annalen},
 journal = {Math. Ann.},
 issn = {0025-5831},
 volume = {318},
 number = {1},
 pages = {149--180},
 year = {2000},
 language = {English},
 doi = {10.1007/s002080000117},
 zbMATH = {1533579},
 Zbl = {1005.32021}
}

@article{zbMATH07681495,
 author = {Dutertre, Nicolas and Moya P{\'e}rez, Juan Antonio},
 title = {Semi-algebraic functions with non-compact critical set},
 fjournal = {Bulletin of the Brazilian Mathematical Society. New Series},
 journal = {Bull. Braz. Math. Soc. (N.S.)},
 issn = {1678-7544},
 volume = {54},
 number = {2},
 pages = {25},
 note = {Id/No 22},
 year = {2023},
 language = {English},
 doi = {10.1007/s00574-023-00340-0},
 zbMATH = {7681495},
 Zbl = {1523.14096}
}

@article{zbMATH05216373,
 author = {Lisca, Paolo},
 title = {On symplectic fillings of {Lens} spaces},
 fjournal = {Transactions of the American Mathematical Society},
 journal = {Trans. Am. Math. Soc.},
 issn = {0002-9947},
 volume = {360},
 number = {2},
 pages = {765--799},
 year = {2008},
 language = {English},
 doi = {10.1090/S0002-9947-07-04228-6},
 zbMATH = {5216373},
 Zbl = {1137.57026}
}

@article{zbMATH07618817,
 author = {Etnyre, John B. and Roy, Agniva},
 title = {Symplectic fillings and cobordisms of lens spaces},
 fjournal = {Transactions of the American Mathematical Society},
 journal = {Trans. Am. Math. Soc.},
 issn = {0002-9947},
 volume = {374},
 number = {12},
 pages = {8813--8867},
 year = {2021},
 language = {English},
 doi = {10.1090/tran/8474},
 zbMATH = {7618817},
 Zbl = {1503.57018}
}

@misc{seminormal,
  title={One-parameter deformation of seminormal toric singularities},
  author={Nemethi, Andr\'as and Sandor, Andr\'as and S{\"u}{\ss}},
  note={in preperation}
}

@article{zbMATH01533625,
 author = {Honda, Ko},
 title = {On the classification of tight contact structures. {I}},
 fjournal = {Geometry \& Topology},
 journal = {Geom. Topol.},
 issn = {1465-3060},
 volume = {4},
 pages = {309--368},
 year = {2000},
 language = {English},
 doi = {10.2140/gt.2000.4.309},
 url = {https://eudml.org/doc/121620},
 zbMATH = {1533625},
 Zbl = {0980.57010}
}

@PhdThesis{fossatithesis,
  author = 	 {Edoardo Fossati},
  title = 	 {Symplectic ﬁllings of virtually
overtwisted contact structures on lens
spaces},
  school = 	 {Scuola Normale Superiore di Pisa},
  year = 	 {2020},
  eprint={2004.12109},
  archivePrefix={arXiv},
}

@article{zbMATH07232802,
 author = {Curmi, Octave},
 title = {Boundary of the {Milnor} fiber of a {Newton} non-degenerate surface singularity},
 fjournal = {Advances in Mathematics},
 journal = {Adv. Math.},
 issn = {0001-8708},
 volume = {372},
 pages = {31},
 note = {Id/No 107281},
 year = {2020},
 language = {English},
 doi = {10.1016/j.aim.2020.107281},
 zbMATH = {7232802},
 Zbl = {1454.32019}
}

@article{zbMATH07224494,
 author = {Ilten, Nathan and Turo, Charles},
 title = {Deformations of smooth complete toric varieties: obstructions and the cup product},
 fjournal = {Algebra \& Number Theory},
 journal = {Algebra Number Theory},
 issn = {1937-0652},
 volume = {14},
 number = {4},
 pages = {907--926},
 year = {2020},
 language = {English},
 doi = {10.2140/ant.2020.14.907},
 zbMATH = {7224494},
 Zbl = {1456.14063}
}

@book{zbMATH05934474,
 author = {Cox, David A. and Little, John B. and Schenck, Henry K.},
 title = {Toric varieties},
 fseries = {Graduate Studies in Mathematics},
 series = {Grad. Stud. Math.},
 issn = {1065-7339},
 volume = {124},
 isbn = {978-0-8218-4819-7},
 year = {2011},
 publisher = {Providence, RI: American Mathematical Society (AMS)},
 language = {English},
 zbMATH = {5934474},
 Zbl = {1223.14001}
}

@incollection{zbMATH05183764,
 author = {Caubel, Cl{\'e}ment},
 title = {Contact structures and non-isolated singularities},
 booktitle = {Singularity theory. Proceedings of the 2005 Marseille singularity school and conference, CIRM, Marseille, France, January 24--February 25, 2005. Dedicated to Jean-Paul Brasselet on his 60th birthday},
 isbn = {978-981-270-410-8},
 pages = {475--485},
 year = {2007},
 publisher = {Singapore: World Scientific},
 language = {English},
 zbMATH = {5183764},
 Zbl = {1129.53059}
}

@article{zbMATH05788162,
 author = {N{\'e}methi, Andr{\'a}s and Popescu-Pampu, Patrick},
 title = {On the {Milnor} fibres of cyclic quotient singularities},
 fjournal = {Proceedings of the London Mathematical Society. Third Series},
 journal = {Proc. Lond. Math. Soc. (3)},
 issn = {0024-6115},
 volume = {101},
 number = {2},
 pages = {554--588},
 year = {2010},
 language = {English},
 doi = {10.1112/plms/pdq007},
 zbMATH = {5788162},
 Zbl = {1204.32020}
}

@Book{GompfKirbyCalc,
  title     = {4-Manifolds and Kirby Calculus,},
  publisher = {Graduate Studies in Mathematics, vol. 20, American Mathematical Society},
  year      = {1999},
  author    = {Robert E. Gompf and Andr\'as I. Stipsicz},
}

@Unpublished{HirzebruchLecNot,
  author = {Hirzebruch, Friedrich},
  title  = {Differentiable manifolds and quadratic forms},
  note   = {Lecture notes, University of California, Berkeley},
  url    = {https://hirzebruch.mpim-bonn.mpg.de/id/eprint/204/},
}

@Article{Durfee1983NeighborhoodsOA,
  author  = {Alan H. Durfee},
  title   = {Neighborhoods of algebraic sets},
  journal = {Transactions of the American Mathematical Society},
  year    = {1983},
  volume  = {276},
  pages   = {517-530},
}

@Article{park2007equivariant,
  author  = {Park, Dae-Heui},
  title   = {Equivariant semialgebraic local-triviality},
  journal = {Journal of the Korean Mathematical Society},
  year    = {2007},
  volume  = {44},
  number  = {1},
  pages   = {179--188},
}

@article{zbMATH06863466,
 author = {Park, Heesang and Park, Jongil and Shin, Dongsoo and Urz{\'u}a, Giancarlo},
 title = {Milnor fibers and symplectic fillings of quotient surface singularities},
 fjournal = {Advances in Mathematics},
 journal = {Adv. Math.},
 issn = {0001-8708},
 volume = {329},
 pages = {1156--1230},
 year = {2018},
 language = {English},
 doi = {10.1016/j.aim.2018.03.002},
 zbMATH = {6863466},
 Zbl = {1390.14018}
}

@article{zbMATH07323066,
 author = {Ilten, Nathan and Manon, Christopher},
 title = {Rational complexity-one T-varieties are well-poised},
 fjournal = {IMRN. International Mathematics Research Notices},
 journal = {Int. Math. Res. Not.},
 issn = {1073-7928},
 volume = {2019},
 number = {13},
 pages = {4198--4232},
 year = {2019},
 language = {English},
 doi = {10.1093/imrn/rnx254},
 zbMATH = {7323066},
 Zbl = {1457.14113}
}
\end{document}